\documentclass[11pt,a4paper,reqno]{amsart}
\usepackage[T1]{fontenc}
\usepackage[utf8]{inputenc}
\usepackage{lmodern,microtype}
\usepackage[a4paper,margin=21.5mm]{geometry}
\usepackage{amsmath,amsthm,amssymb,mathtools,enumitem}
\usepackage[numbers,square]{natbib}
\usepackage[unicode,hidelinks,bookmarksnumbered]{hyperref}
\usepackage{bookmark}
\hypersetup{pdftitle={A sharp H\"older threshold for uniqueness in stochastic evolution equations with singular drift},
  pdfauthor={Shuaishuai Lu, Xue Yang, Yong Li}}
\providecommand{\doi}[1]{\href{https://doi.org/#1}{doi:\nolinkurl{#1}}}

\setlist[enumerate]{leftmargin=2.3em,itemsep=3pt,topsep=3pt,parsep=0pt}
\numberwithin{equation}{section}
\theoremstyle{plain}
\newtheorem{theorem}{Theorem}[section]
\newtheorem{lemma}[theorem]{Lemma}
\newtheorem{proposition}[theorem]{Proposition}
\newcommand{\R}{\mathbb R}
\newcommand{\E}{\mathbb E}
\newcommand{\PP}{\mathbb P}
\newcommand{\ind}{\mathbf 1}
\newcommand{\dd}{\,\mathrm{d}}
\newcommand{\norm}[1]{\lVert #1\rVert}
\newcommand{\ip}[2]{\langle #1,#2\rangle}
\newcommand{\FF}{\mathcal F}
\newcommand{\RR}{\mathcal R}
\DeclareMathOperator{\Law}{Law}
\DeclareMathOperator{\Tr}{Tr}
\newtheorem{corollary}[theorem]{Corollary}

\title[A sharp H\"older threshold for uniqueness]
  {A sharp H\"older threshold for uniqueness in stochastic evolution equations with singular drift}
\author[Shuaishuai Lu]{Shuaishuai Lu}
\address[Shuaishuai Lu]{School of Mathematics and Statistics, and Center for Mathematics and Interdisciplinary Sciences, Northeast Normal University, Changchun 130024, P. R. China}
\email{lushuaishuai@nenu.edu.cn}
\author[Xue Yang]{Xue Yang}
\address[Xue Yang]{College of Mathematics, Jilin University, Changchun 130012, P. R. China}
\email{xueyang@jlu.edu.cn}
\author[Yong Li]{Yong Li}
\address[Yong Li]{College of Mathematics, Jilin University, Changchun 130012, P. R. China}
\email{liyong@jlu.edu.cn}
\date{}

\begin{document}

\begin{abstract}
We study uniqueness for stochastic evolution equations with
drift $-Lx+L^\gamma f(x)$ and additive cylindrical Brownian
noise, where $L$ is a positive self-adjoint operator with
trace-class inverse and $0\le\gamma<1$.
For the Dirichlet Laplacian on $(0,\pi)$, we determine the
sharp H\"older threshold for both uniqueness in law and
pathwise uniqueness. For $0<\alpha\le1$, each property holds
for every bounded globally $\alpha$-H\"older coefficient and
every initial state if and only if $2\gamma<1+\alpha$.
At equality, a sufficiently small local $\alpha$-H\"older
seminorm ensures pathwise uniqueness. At the same critical
exponent, we construct a nonlocal $\alpha$-H\"older coefficient
of arbitrarily small supremum norm for which uniqueness in law
fails for every initial state. The spectral Galerkin
approximations have exactly two limit points with mutually
singular laws at every positive time, while the full equation
admits a continuum of strong solutions driven by the same noise.
For general $L$, we resolve an open problem of Enrico Priola
by establishing uniqueness in law at $\gamma=1/2$ for every
initial state and every continuous coefficient of at most
linear growth. The proof uses a sharp $L^2$ gradient estimate
with respect to the occupation measure of an
Ornstein--Uhlenbeck process.
\end{abstract}
\maketitle
\setlength{\abovedisplayskip}{4pt plus 2pt minus 2pt}
\setlength{\belowdisplayskip}{4pt plus 2pt minus 2pt}
\setlength{\abovedisplayshortskip}{0pt plus 1pt}
\setlength{\belowdisplayshortskip}{2pt plus 1pt}

\section{Introduction}\label{sec:intro}

Let $H$ be a separable real Hilbert space and let $L$ be a positive
self-adjoint operator on $H$ with trace-class inverse. We consider
the stochastic evolution equation
\begin{equation}\label{eq:model}
 \mathrm dX_t=(-LX_t+L^\gamma f(X_t))\dd t+\mathrm dW_t,
 \qquad X_0=x\in H,
\end{equation}
where $0\le\gamma<1$ and $W$ is a cylindrical Wiener process on $H$.
For $\gamma>0$, the drift $L^\gamma f$ need not take values in $H$
even when $f:  H\to H$ is bounded and continuous.
At the critical power $\gamma=1/2$, Enrico Priola
\citep{Priola23}
raised an open problem which, in our notation,
can be stated as follows:

\begin{quote}
\itshape
Does uniqueness in law hold for every initial state $x\in H$
whenever $f:  H\to H$ is continuous and has at most linear growth?
\end{quote}

\noindent
We answer this question affirmatively in
Theorem~\ref{th:main}(i).
Weak existence under these assumptions was already established
in \citet{Priola23}.
The uniqueness assertion was originally stated in
\citet[Theorem~1]{Priola21}, but the proof relied on an
$L^\infty$ gradient estimate that fails in general
\citep[Corollary~7]{DP}.
The corrected theorem \citep{Priola23}
requires $f$ to be H\"older continuous on bounded sets.
We remove this additional regularity assumption.

For each $1/2<\gamma<1$, \citet[Remark~4]{Priola23}
further conjectured that uniqueness in law can fail for a
bounded H\"older continuous coefficient and some initial state.
We confirm this conjecture for the positive Dirichlet Laplacian
on $(0,\pi)$. In fact, for each such $\gamma$, we construct
a bounded globally $(2\gamma-1)$-H\"older coefficient for which
uniqueness in law fails for \emph{every} initial state
(Theorem~\ref{th:nonunique}).
For this Laplacian, we determine the sharp H\"older threshold
for both uniqueness in law and pathwise uniqueness.
More precisely, fix $0<\alpha\le1$ and let $H=L^2(0,\pi)$.
Each of these two properties holds for every bounded globally
$\alpha$-H\"older coefficient $f:  H\to H$ and every $x\in H$
if and only if
\[
                         2\gamma<1+\alpha.
\]
This equivalence is established in Corollary~\ref{co:sharp}.

At the critical exponent $\alpha=2\gamma-1>0$, a sufficiently
small local $\alpha$-H\"older seminorm of $f$ still ensures
pathwise uniqueness. Smallness of the supremum norm alone
does not even guarantee uniqueness in law.
Indeed, for every $\varepsilon>0$, we construct a globally
$\alpha$-H\"older coefficient $f$ with
$\|f\|_\infty\le\varepsilon$ for which each Galerkin equation
has a unique strong solution, yet the Galerkin approximations
have exactly two limit points whose laws are mutually singular
at every positive time. For the full equation, we construct
a continuum of strong solutions driven by the same noise.
On a single event of probability one, their values are pairwise
distinct for every initial state and every positive time.

\subsection{Main results}

Write $|\cdot|$ for the norm of $H$ and $S(t)=e^{-tL}$.
A weak mild solution of \eqref{eq:model} is a continuous adapted
$H$-valued process $X$ on a filtered probability space carrying
a cylindrical Wiener process $W$ relative to that filtration,
such that almost surely for all $t\ge0$,
\begin{equation}\label{eq:mild}
 X_t=S(t)x+\int_0^t L^\gamma S(t-s)f(X_s)\dd s
                    +\int_0^t S(t-s)\dd W_s .
\end{equation}
For continuous $f$ or bounded Borel $f$, the estimate
$\|L^\gamma S(t)\|\le C_\gamma t^{-\gamma}$ ensures that the
drift integral is well defined even when $f(X_s)\notin D(L^\gamma)$.

Uniqueness in law, or weak uniqueness, means that all weak mild
solutions from $x$ have the same law on $C([0,\infty),H)$.
Pathwise uniqueness means that two solutions on the same filtered
probability space with the same initial state and driving noise
are indistinguishable. A strong solution is a mild solution adapted
to the completed natural filtration of the prescribed noise.

Fix an orthonormal eigenbasis of $L$ ordered by nondecreasing
eigenvalue. Let $\Pi_m$ be the orthogonal projection onto the first
$m$ eigenvectors, with $\Pi_m=I$ for $m\ge\dim H$.
We denote by $X^{[m],x}$ a Galerkin solution on $\Pi_m H$ with
initial state $\Pi_m x$, coefficient $(\Pi_m f)|_{\Pi_m H}$
and noise $\Pi_m W$. We omit $x$ when it is fixed.
For $0<\alpha\le1$ and $U\subseteq H$ put
\[
 [f]_{\alpha,U}
 =\sup_{\substack{y,z\in U\\y\ne z}}
       \frac{|f(y)-f(z)|}{|y-z|^\alpha},
 \qquad
 \omega_{f,U}(r)
 =\sup_{\substack{y,z\in U\\|y-z|\le r}}|f(y)-f(z)|.
\]
A condition holds locally if each point of $H$ is the centre
of a ball $U$ of positive radius on which it holds.
We use the following hypotheses.
\begin{enumerate}[label=\textup{(H\arabic*)},ref=(H\arabic*),
                  leftmargin=3.1em]
\item\label{hyp:L}
$H$ is a separable real Hilbert space and $L$ is self-adjoint
on $H$ with $L\ge\lambda_*I$ for some $\lambda_*>0$ and
$\Tr L^{-1}<\infty$.

\item\label{hyp:f}
The map $f:H\to H$ is continuous and satisfies
$|f(y)|\le C(1+|y|)$ for all $y\in H$.
\end{enumerate}

For $\gamma\le1/2$ these hypotheses suffice for uniqueness in law.
To compare solutions driven by the same noise, we impose a local
condition on the modulus of continuity of $f$.

\begin{theorem}\label{th:main}
Assume \ref{hyp:L} and \ref{hyp:f}, and let $x\in H$.
\begin{enumerate}
\item[(i)]
If $0\le\gamma\le1/2$, then \eqref{eq:model} admits a weak mild
solution that is unique in law.

\item[(ii)]
Suppose that one of the following local conditions holds.
\begin{enumerate}[label=\textup{(J\arabic*)},ref=J\arabic*,
                  start=1,leftmargin=3.1em]
\item\label{eq:dinicond}
$0\le\gamma\le1/2$ and $f$ satisfies the Dini condition
$\int_0^1 r^{-1}\omega_{f,U}(r)\dd r<\infty$.

\item\label{eq:smallcond}
$1/2<\gamma<1$ and $f$ satisfies the H\"older bound
$[f]_{2\gamma-1,U}\le\varepsilon_\gamma$,
where $\varepsilon_\gamma>0$ is a sufficiently small constant
depending only on $\gamma$.
\end{enumerate}
Then \eqref{eq:model} admits a strong solution, and both pathwise
uniqueness and uniqueness in law hold. Moreover, for every $0<T<\infty$,
the full sequence of Galerkin solutions $X^{[m],x}$ driven by
the same $W$ converges to the strong solution in
$L^2(\Omega;C([0,T],H))$.
\end{enumerate}
If the growth bound in \ref{hyp:f} is dropped, the uniqueness
assertions in \textup{(i)} and \textup{(ii)} remain valid on every
fixed finite interval $[0,T]$ on which both solutions are defined.
\end{theorem}

In \eqref{eq:smallcond} the radius of $U$ may depend on its centre,
whereas $\varepsilon_\gamma$ depends only on $\gamma$. The next
result shows that smallness of $\|f\|_\infty$ cannot replace this
local bound on the critical H\"older seminorm.

\begin{theorem}\label{th:nonunique}
Let $H=L^2(0,\pi)$ and let $L$ be the positive Dirichlet Laplacian.
For every $1/2<\gamma<1$ and $\varepsilon>0$ there exists a globally
$(2\gamma-1)$-H\"older map $f:H\to H$ satisfying
$\|f\|_\infty\le\varepsilon$ with the following properties.
For each prescribed $W$ one can choose versions of all the processes
below and a single event $\Omega'$ of probability one on which
the pathwise assertions in both parts hold simultaneously for all
$x\in H$.
\begin{enumerate}
\item[(i)]
For each $x\in H$, every Galerkin equation has a unique strong
solution. There are strong solutions $X^{(0),x}$ and $X^{(1),x}$
of \eqref{eq:model} driven by $W$ whose laws at each positive time
are mutually singular. On $\Omega'$, for every $x\in H$, these are
exactly the two limit points of $X^{[m],x}$ in
$C_{\mathrm{loc}}([0,\infty),H)$.

\item[(ii)]
For each $x\in H$ there are exactly $2^{\aleph_0}$ strong solutions
driven by $W$, up to indistinguishability. Among them one can choose
a family $Y^{a,x}$, $a\in[0,1]$, with $Y^{i,x}=X^{(i),x}$ for
$i=0,1$. On the same event $\Omega'$, the map $a\mapsto Y_t^{a,x}$
is injective for every $x\in H$ and every $t>0$.
For each $x$, the marginal laws of this family are pairwise distinct
at every $t>0$, and the path laws on $[0,T]$ are pairwise singular
for every $T>0$.
\end{enumerate}
\end{theorem}

Although pathwise uniqueness is the stronger property,
Theorems~\ref{th:main}(ii) and~\ref{th:nonunique}(i) yield the
same threshold for both notions of uniqueness when each is required
to hold throughout a H\"older class.

\begin{corollary}\label{co:sharp}
Let $H$ and $L$ be as in Theorem~\ref{th:nonunique}, and fix
$0\le\gamma<1$ and $0<\alpha\le1$. The following are equivalent.
\begin{enumerate}
\item[(a)] $2\gamma<1+\alpha$.
\item[(b)] For every bounded globally $\alpha$-H\"older $f:H\to H$
and every $x\in H$, pathwise uniqueness holds.
\item[(c)] For every such $f$ and $x$, uniqueness in law holds.
\end{enumerate}
\end{corollary}

For $\alpha<2\gamma-1$, even the full $\alpha$-H\"older norm of
the counterexample can be made arbitrarily small
(Section~\ref{sec:separation}).

At $\gamma=1/2$, Theorem~\ref{th:main}(i) applies beyond the
H\"older classes considered in Corollary~\ref{co:sharp}.
Consider the stochastic heat equation of
\citet{Priola23}
with a flux independent of the spatial variable,
\[
 \partial_t u=\partial_\xi^2u+\partial_\xi h(u)+\dot W,
 \qquad u(0,\cdot)=x\in L^2(0,\pi),
\]
where $\dot W$ is space-time white noise and $u$ satisfies zero
Dirichlet boundary conditions on $(0,\pi)$. Setting
$f(u)=L^{-1/2}\partial_\xi h(u)$, we obtain an equation of the form \eqref{eq:model} with $\gamma=1/2$.
As shown in Section~\ref{sec:flux}, uniqueness in law holds for every
continuous flux $h:\R\to\R$ of at most linear growth.
This includes, for instance,
\[
 h(0)=0,\qquad
 h(z)=\frac{1}{\log(e+|z|^{-1})},\quad z\ne0,
\]
for which the associated coefficient $f$ fails the local Dini
condition \eqref{eq:dinicond} at the origin.

\subsection{Related results and methods}\label{sec:related}

In the heat equation above, a spatial derivative acts on the
flux $h(u)$. For comparison, consider the stochastic heat
equation on $\R$ driven by space-time white noise, with a
reaction term $b(u)$ in place of $\partial_\xi h(u)$. In this
case the singularity may lie in the scalar coefficient $b$ itself.
For bounded Borel $b:\R\to\R$, \citet{BM} prove
path-by-path uniqueness on a single event of probability one
for all starting times and all bounded measurable initial
profiles. For a finite nonnegative Radon measure $b$,
\citet{ABLM} prove strong existence and uniqueness
for bounded measurable initial data.

For $H$-valued drifts ($\gamma=0$), \citet{DPFPR}
prove pathwise uniqueness for bounded Borel $f$ under
$\Tr L^{-1+\xi}<\infty$ for some $\xi\in(0,1)$. Their result
holds for almost every initial state with respect to the invariant
Gaussian measure $\mathcal N(0,\tfrac12 L^{-1})$ of the linear
equation. Under the same trace condition, \citet{Wang}
proves pathwise uniqueness up to the lifetime for every initial
state, allowing a class of nondegenerate multiplicative noises
and requiring on each ball a Dini modulus $\omega$ for the drift
with $\omega^2$ concave. For additive cylindrical
noise and bounded H\"older continuous drifts,
\citet{ABGS} prove strong well-posedness for every
initial state under \ref{hyp:L}.

For $\gamma>0$ the spatial operator $L^\gamma$ in \eqref{eq:mild}
introduces a singularity even for bounded continuous $f$.
Under \ref{hyp:f},
\citet{Priola23} proved weak existence
at $\gamma=1/2$ and indicated how to obtain weak existence for
$0<\gamma<1$ and weak uniqueness for $\gamma<1/2$.
One difficulty at $\gamma=1/2$ is that, in infinite dimension,
\[
 t\longmapsto\|\mathcal Q_t^{-1/2}S(t)L^{1/2}\|,
 \qquad \mathcal Q_t=\int_0^t S(2s)\dd s,
\]
is not integrable at zero. \citet[Corollary~7]{DP} showed
that even when the eigenvalues of $L$ are $\lambda_k=k^2$,
the supremum norm of the test function cannot control the
weighted gradient of the Ornstein--Uhlenbeck resolvent at
the origin.

Our approach uses a space-time estimate that depends on the
initial state. Fix $a\in H$, let $Y$ solve \eqref{eq:model} with
$\gamma=1/2$ and $f\equiv a$, and denote its semigroup by $P_t^a$.
For $T>0$ put
$
 \mu(\dd t,\dd y)=\dd t\,\Law(Y_t)(\dd y)$ and $
 \RR g(u,y)=\int_u^T P_{s-u}^a g(s,\cdot)(y)\dd s.
$
The key estimate in Lemma~\ref{le:addgrad} is
\[
 \|L^{1/2}D_y\RR g\|_{L^2(\mu;H)}
 \le \sqrt2\,\|g\|_{L^2(\mu)}
\]
for smooth cylindrical tests $g$ of compact support in time and
in the projected variables. The constant $\sqrt2$ is optimal
uniformly in the spectrum, dimension and time horizon.
The estimate yields uniqueness in law for Borel coefficients
satisfying $\|f-a\|_\infty<1/\sqrt2$. For continuous $f$, we
freeze the coefficient at $a=f(z)$ and localize the comparison of
solution laws to a neighbourhood of each $z\in H$.

For pathwise uniqueness at $\gamma=1/2$ with cylindrical noise,
\citet{ABOS} assume that $f$ is uniformly close to a
constant and $\alpha$-H\"older on bounded sets for some
$0<\alpha<1$. Their condition~(9) requires $\Tr L^{-\alpha+2\xi}<\infty$ for some
$\xi>0$. For the Dirichlet Laplacian on $(0,\pi)$ this requires
$\alpha>1/2$. Under \ref{hyp:L} the local Dini condition \eqref{eq:dinicond}
suffices for pathwise uniqueness, with no global smallness assumption on $f$.
The main point is to smooth the coefficient at a scale depending
on the time lag $s$. After localization, the derivative estimates
involve the kernel $s^{-3/4}+s^{-1}\omega_{f,U}(\sqrt{s})$,
which is integrable at zero under \eqref{eq:dinicond}.

For larger powers of $L$ the regularity of the noise matters.
With noise $L^\rho\dd W$, \citet{BOS} prove
uniqueness in law on a bounded interval for bounded continuous
pointwise nonlinearities when $1/2\le\gamma<3/4$ and
$\gamma-1/2<\rho<1/4$. For \eqref{eq:model} with $1/2<\gamma<1$,
\citet[Theorem~1.3 and Remark~1.4]{Han} obtains uniqueness in law
under \ref{hyp:f}, $\Tr L^{-1+\xi}<\infty$ for some $\xi>0$ and a
uniform H\"older bound of order $\alpha>\gamma$ at distances at
most one. The result also covers certain nondegenerate
multiplicative noises. For additive cylindrical noise,
Theorem~\ref{th:main}(ii) yields pathwise uniqueness under
\ref{hyp:L} for locally $\alpha$-H\"older coefficients whenever
$\alpha>2\gamma-1$. At $\alpha=2\gamma-1$ the local smallness
condition \eqref{eq:smallcond} suffices.

The difficulty at $\beta=2\gamma-1>0$ is that the weighted
gradient bound for $\beta$-H\"older test functions has a
nonintegrable singularity of order $s^{-1}$. This order is sharp
for unbounded $L$ (Section~\ref{app:weight}). To compare two solutions $X,Y$
driven by the same noise, we estimate the components of $X-Y$
on spectral bands $L\sim a^{-2}$ by time averages of
$g(X)-g(Y)$ at scale $a^2$ for Lipschitz functions $g$.
To control these averages in terms of the same spectral components,
we use Lemma~\ref{le:stopconv} to integrate over the time lag
before estimating the second moment of the stochastic integral.

When several solutions are driven by the same noise, which of
them can a given Galerkin scheme select? For the stochastic
Navier--Stokes equations, nonuniqueness of probabilistically
strong, analytically weak solutions is known in dimension three
with trace-class noise \citep{HZZ} and in dimension two with
space-time white noise \citep{LZ}. In three dimensions with additive
trace-class noise, \citet{HZZJEMS}
distinguish two martingale solutions by their expected energies.
One is obtained by Galerkin approximation and the other by
extending a solution constructed by convex integration.

In Theorem~\ref{th:nonunique}(i), two subsequences of the same
Galerkin sequence driven by the same noise converge almost surely
to solutions whose laws are mutually singular at every positive
time. For some integer $n_0\ge1$, the nonlinear drift acts only on
the modes $k_n=256^n$, $n\ge n_0$, which we call active.
The force on mode $k_n$ depends only on the state in mode
$k_{n+1}$ and favours alternating signs. In a deterministic
shell model, \citet{Palasek} uses two pairings
of adjacent modes. In our example, if $k_N\le m<k_{N+1}$,
the parity of $N$ determines which limit the Galerkin
approximations approach.
The difficulty is to recover this parity from the state at every
positive time despite the noise. Conditional on the higher modes,
the probability of an event controlling a sign error can exceed
$1/2$. The joint estimate in Lemma~\ref{le:windows} controls
these events at several levels and times. We then restart the two
limits on successively shorter intervals to construct a continuum
of strong solutions that separate simultaneously for all initial
states and all positive times.

The remainder of the paper is organized as follows.
Section~\ref{sec:paths} proves Theorem~\ref{th:main}(i) and applies
it to the stochastic heat equation with a continuous flux.
Section~\ref{sec:ref} establishes a comparison up to a stopping
time under the Dini condition at $\gamma=1/2$.
Section~\ref{sec:criticalstrong} treats the critical H\"older
exponent for $\gamma>1/2$ and completes the proof of Theorem~\ref{th:main}(ii).
After localization, we use pathwise uniqueness to construct the
strong solution and prove convergence of the Galerkin approximations.
Section~\ref{sec:example} proves Theorem~\ref{th:nonunique} and
Corollary~\ref{co:sharp}.

\section{Uniqueness in law at the half power}\label{sec:paths}

At $\gamma=1/2$ we compare occupation measures for $f$ and a
constant coefficient. A bound for small Borel perturbations
will yield uniqueness in law by localization.

\subsection{Path regularity and weak solutions}\label{sec:canonical}

The compactness argument for weak existence applies throughout
the range $0\le\gamma<1$. In the eigenbasis $(e_j)$ fixed in
Section~\ref{sec:intro}, write
\[
 Le_j=\lambda_j e_j,\qquad y_j=\ip{y}{e_j},\qquad
 E_m=\Pi_m H,\qquad L_m=L|_{E_m},\qquad
 \mathcal X_T=C([0,T],H).
\]
If $d=\dim H<\infty$, we restrict coordinate tests and estimates
involving $\lambda_m$ to $m\le d$. We use the stochastic integral
of \citet{DPZ} and denote the coordinates of $W$ by $W_j$.

\begin{lemma}\label{le:paths}
For every $0<T<\infty$, the stochastic convolution
$
 Z(t)=\sum_j e_j\int_0^t e^{-\lambda_j(t-s)}\dd W_j(s)
$
converges in $L^2(\Omega;\mathcal X_T)$, where the $W_j$ are
independent real Brownian motions. The operator
\begin{equation}\label{eq:conv}
 (\mathcal K_\gamma b)(t)=\int_0^t L^\gamma S(t-s)b(s)\dd s
\end{equation}
is compact from $L^\infty(0,T;H)$ into $\mathcal X_T$ for
$0\le\gamma<1$.
\end{lemma}

\begin{proof}
For integers $q\ge0$ project $W$ and the series defining $Z$
onto the band $[2^q,2^{q+1})$. Denote the resulting processes by
$W^q,Z^q$ and the band dimension by $d_q$. We claim that
\begin{equation}\label{eq:OU-cont}
 \E\sup_{t\le T}|Z^q(t)|^2
 \le C_T 2^{-q}(d_q+q+1).
\end{equation}
Consider a nonempty band. On a grid of mesh $2^{-q}$, every unit
projection of $Z^q$ at a grid point has variance at most $2^{-q}$.
If $s$ is the left endpoint of the grid interval containing $t$, then
\[
 Z^q(t)=S(t-s)\left(Z^q(s)+\int_s^t e^{(v-s)L}\dd W^q(v)\right).
\]
Since $(v-s)\lambda_j\le2$ on this interval and band, each unit
projection of the martingale inside the parentheses has quadratic
variation at most $e^4 2^{-q}$. A $1/2$-net of the unit sphere with
at most $5^{d_q}$ points controls the norm by twice the largest
absolute projection on the net. By contractivity of $S$, the Gaussian
tail bound at the grid points and the exponential martingale
inequality on the intervals,
\[
 \PP\left(\sup_{t\le T}|Z^q(t)|>r\right)
 \le\min\big(1,C_T 2^q5^{d_q}\exp(-c2^q r^2)\big),\qquad r>0 .
\]
Integration in $r^2$ proves \eqref{eq:OU-cont}. There are only
finitely many eigenvalues below one and
$\sum_{q\ge0}2^{-q}d_q\le2\Tr L^{-1}$. Thus the right side of
\eqref{eq:OU-cont} is summable. By orthogonality, the squared
supremum norm of any tail is bounded by the sum of the squared
supremum norms over the bands it meets, even for a partial band.
This proves convergence.

Extend $L^\gamma S(t)$ by zero outside $(0,T)$. The kernel is
integrable in operator norm, so continuity of translations in $L^1$
implies equicontinuity of the image of the unit ball under
$\mathcal K_\gamma$. Compactness of $L^\gamma S(t)$ for $t>0$ and
dominated convergence imply
\[
 \|(I-\Pi_m)\mathcal K_\gamma\|_{L^\infty(0,T;H)\to\mathcal X_T}
 \le\int_0^T\|(I-\Pi_m)L^\gamma S(t)\|\dd t\longrightarrow0 .
\]
Each $\Pi_m\mathcal K_\gamma$ is compact by Arzel\`a--Ascoli,
and so is $\mathcal K_\gamma$.
\end{proof}

For Sections~\ref{sec:coupling} and~\ref{sec:example} we construct the noise
histories on any space carrying the prescribed $W$. Write $\mathcal W$
for the product of the real continuous path spaces starting at zero,
with convergence locally uniform in each coordinate. At nonnegative
dyadic times $q$ use representatives of $W_q(e_j)$ measurable in the
natural noise filtration at $q$, taking value zero at time zero. Let $P_n$ be their
coordinatewise linear interpolation at mesh $2^{-n}$. The event
$E_0$ of convergence in $\mathcal W$ has probability one. Indeed
the countable array of samples has the same law as the dyadic evaluations on
product Wiener space, where the interpolants converge on every
continuous path. Hence $\Xi=\lim_nP_n$, set to zero on failure,
has product Wiener law.

For the value of a process at $t$ we use only the history
\[
 q_n(t)=2^{-n}(\lceil 2^nt\rceil-1)^+,\qquad
 \Xi^t=\lim_n P_n(\,\cdot\wedge q_n(t)),
\]
again using zero on failure of this limit. For fixed $n$ the stopped
interpolant is left-continuous in $t$ and uses only samples through
$q_n(t)$. Hence $\Xi^t$ is predictable for the natural noise filtration
by the Cauchy criterion in $\mathcal W$. To see that the same
event works for all $t$, write $P_{n,j}$ for the $j$th coordinate
of $P_n$. On $E_0$, for each $T>0$ and $j$, the bound
$0\le t-q_n(t)\le2^{-n}$ implies
\[
 \begin{aligned}
 &\sup_{0\le s,t\le T}
 |P_{n,j}(s\wedge q_n(t))-\Xi_j(s\wedge t)|\\
 &\le\sup_{0\le u\le T}|P_{n,j}(u)-\Xi_j(u)|
 +\sup_{\substack{u,v\in[0,T]\\|u-v|\le2^{-n}}}
 |\Xi_j(u)-\Xi_j(v)|\longrightarrow0 .
 \end{aligned}
\]
Thus $\Xi^t=\Xi(\cdot\wedge t)$ for every $t\ge0$ on $E_0$.
Let $U(t,p,w)$ be jointly Borel with parameter $p$ and satisfy
$U(t,p,w)=U(t,p,w(\cdot\wedge t))$ for all arguments. Then
$U(t,p,\Xi^t)$ is predictable for each $p$. On $E_0$ it equals
$U(t,p,\Xi)$ simultaneously for every $t,p$.

For each $j$, $\widehat W_j(t)=\Xi^t_j(t)$ is a continuous version
of $W_t(e_j)$ by mean square continuity and dyadic approximation.
Integration by parts and Lemma~\ref{le:paths} yield, on a single event
$E\subseteq E_0$ of probability one, for all $t$,
\[
 Z(t)=\lim_{m\to\infty}\sum_{j\le m}
 \left(\Xi_j(t)-\lambda_j\int_0^t e^{-\lambda_j(t-s)}
                         \Xi_j(s)\dd s\right)e_j .
\]
Indeed the coordinate identities hold simultaneously by countability
and continuity, and the projections of $Z$ converge locally uniformly
by compactness of its range on each finite interval. Thus the
coordinate construction in Section~\ref{sec:example} uses the convolution of the
given $W$. On a finite horizon one simply extends each interpolant
constantly past the last available grid point up to the horizon.

For each $t,h$, $\sum_{j\le m} h_j\Xi_j(t)\to W_t(h)$ in $L^2$.
Thus every event in the completed noise $\sigma$-field agrees modulo
null sets with an event in $\sigma(\Xi)$. Indeed this property holds
for each generating event and is closed under complements and
countable unions. It requires no common exceptional set over $h\in H$.
To pass to weak limits and condition on the past, we need
a characterization of solution laws in terms of the state
path alone. Let $X$ be the coordinate process on $\mathcal X_T$.
For continuous $f$ or bounded Borel $f$ define
\begin{equation}\label{eq:residual}
 M_j^f(t)=X_j(t)-X_j(0)
       +\int_0^t\big[\lambda_jX_j(r)-\lambda_j^\gamma f_j(X_r)\big]\dd r .
\end{equation}
The residuals are continuous in time and Borel in the path by
joint continuity of evaluation and the pathwise bounds on the
Borel integrands. A probability measure on $\mathcal X_T$
is a solution law from $x$ if and only if $X_0=x$ almost surely and
each $M^{f,m}=(M_1^f,\ldots,M_m^f)$ is a standard Brownian motion
in the filtration of $X$.

Indeed, the scalar mild equations imply $M_j^f=W_j$. Conversely,
for each $v\in H$, Doob's inequality implies convergence of
$\sum_jv_jM_j^f$ in $L^2(\Omega;C([0,T],\R))$. Joint Gaussianity of increments
and independence of the past pass to the limit. This defines a
cylindrical Wiener process in the usual augmentation of the state
filtration. Scalar variation of
constants yields \eqref{eq:mild} coordinatewise. By Lemma~\ref{le:paths}
and boundedness of $f(X_\cdot)$ on $[0,T]$, all terms have continuous
$H$-valued paths, so equality on a countable dense set of times suffices.

We shall use the equivalent identities
\begin{equation}\label{eq:tests}
 \E\big[F\exp\{i\ip{\theta}{M^{f,m}(t)-M^{f,m}(s)}\}\big]
      =e^{-|\theta|^2(t-s)/2}\E F ,
\end{equation}
where $s<t$, $\theta\in\R^m$ and $F$ is a bounded measurable
function of the path up to $s$. It suffices to take times in
$([0,T]\cap\mathbb Q)\cup\{T\}$, rational $\theta$ and exponentials
of $i$ times rational linear combinations of finitely many past
coordinates at such times. Indeed, continuity and uniqueness of
characteristic functions yield independence of the increment from
these coordinates, which generate the past $\sigma$-field. For
arbitrary $s<t$ approximate the two times from above and use
path continuity and bounded convergence.

Under a solution law, fix $u<T$ and let $\mathcal G$ be
generated by the path through $u$ or by finitely many past
states including $X_u$. Let $K_\omega$ be a regular conditional
law of $X^u=X_{u+\cdot}$ given $\mathcal G$. Since
\[
 M_j^f(t)(X^u)=M_j^f(u+t)(X)-M_j^f(u)(X),
\]
we may apply \eqref{eq:tests} at $u+s,u+t$ with test
$A F(X^u)$, where $0\le s<t\le T-u$, $F$ is a bounded Borel
test of the path through $s$ and $A$ is any bounded $\mathcal G$-measurable
variable. It follows that almost surely
\[
 \int F(y)e^{i\ip{\theta}{M^{f,m}(t)(y)-M^{f,m}(s)(y)}}
             K_\omega(\dd y)
 =e^{-|\theta|^2(t-s)/2}\int F(y)K_\omega(\dd y).
\]
For the countable class of tests on $[0,T-u]$, these identities
hold off a single null set. Since $X_u$ is $\mathcal G$-measurable,
$K_\omega$ is almost surely a solution law from $X_u(\omega)$.
This requires no Markov assumption.

Under the growth bound in \ref{hyp:f}, the two assertions of
Lemma~\ref{le:paths} yield tightness of the Galerkin laws.
Continuity of $f$ allows us to identify their weak limits.

\begin{proposition}\label{pr:exist}
Assume \ref{hyp:L} and \ref{hyp:f} and let $0\le\gamma<1$.
For every $x\in H$, \eqref{eq:model} admits a global weak mild
solution. For fixed $f,T$, the solution laws on $\mathcal X_T$
are tight as the initial point ranges over a compact set. Every
weak limit along $x_n\to x$ is a solution law from $x$.
\end{proposition}

\begin{proof}
Fix $m$ and set $B_m(y)=-L_m y+L_m^\gamma\Pi_m f(y)$ on $E_m$,
$W^m=\Pi_m W$. For $h>0$ put $\pi_h(s)=h\lfloor s/h\rfloor$ and
\[
 X^h_t=\Pi_m x+\int_0^t B_m(X^h_{\pi_h(s)})\dd s+W^m_t .
\]
Write $\omega_v(r)$ for the modulus of continuity of a path
$v$ on $[0,T]$. By linear growth and Gronwall's inequality,
with $R=C_{m,T,x}(1+\|W^m\|_\infty)$,
\[
 \|X^h\|_\infty+\|B_m(X^h)\|_\infty\le R,\qquad
 \omega_{X^h}(r)\le Rr+\omega_{W^m}(r).
\]
Thus $(X^h,W^m)$ is tight. Uniform continuity of $B_m$ on
$\overline B(0,R)\subset E_m$ implies almost surely
\[
 \sup_{t\le T}\left|X_t^h-\Pi_m x-W_t^m
          -\int_0^t B_m(X_s^h)\dd s\right|
 \le T\,\omega_{B_m(X^h)}(h)\longrightarrow0 .
\]
Every weak limit $(X^{[m]},W^m)$ therefore satisfies the
projected equation. Testing the noise
increments as in \eqref{eq:tests} against bounded continuous
cylinder functions of the joint past shows that $W^m$ remains
Brownian in the joint filtration. Tightness on all integer
horizons allows us to take the limit on locally uniform path space.

On each solution space extend $W^m$ by independent coordinates
if needed and put $A_m=C_T(1+|x|+\|\Pi_m Z\|_{\mathcal X_T})$.
By the mild formula and linear growth, with constants independent
of $m$,
\[
 |X^{[m]}_t|\le A_m+C_\gamma'\int_0^t(t-s)^{-\gamma}|X^{[m]}_s|\dd s .
\]
Choose $\eta$ so that $C_\gamma'\int_0^\infty e^{-\eta s}s^{-\gamma}\dd s\le1/2$.
Multiplying by $e^{-\eta t}$ and taking the supremum, we obtain
\[
 \sup_{t\le T} e^{-\eta t}|X^{[m]}_t|
 \le A_m+\tfrac12\sup_{t\le T} e^{-\eta t}|X^{[m]}_t|,
 \qquad \|X^{[m]}\|_{\mathcal X_T}\le 2e^{\eta T}A_m .
\]
The same bound holds for any solution of the full equation with
$Z$ in place of $\Pi_m Z$.

By Lemma~\ref{le:paths} the laws of $\Pi_m Z$ are tight. Thus
$\|\Pi_m f(X^{[m]})\|_\infty$ is bounded in probability uniformly
in $m$. The operator in \eqref{eq:conv} is compact and
$S(\cdot)\Pi_m x\to S(\cdot)x$ in $\mathcal X_T$, so the mild formula
implies tightness of the projected laws. The same argument applies
to the full equation for initial points in a compact set, by
continuity of $x\mapsto S(\cdot)x$ into $\mathcal X_T$.

Take a subsequential weak limit on $C_{\mathrm{loc}}([0,\infty),H)$.
For any fixed number of coordinates, the projected laws eventually
satisfy \eqref{eq:tests} with the residuals in
\eqref{eq:residual}. These are continuous path functionals for
continuous $f$, since on each compact time interval the ranges of
a uniformly convergent sequence of paths and its limit lie in one
compact set. Passing to the limit for bounded continuous tests
proves existence and, for the full equation with $x_n\to x$, the
assertion about weak limits.
\end{proof}

\subsection{The Ornstein--Uhlenbeck process from a prescribed point}\label{sec:estimate}

We now turn to uniqueness in law at $\gamma=1/2$.
In infinite dimension the kernel in the pointwise gradient
bound is not integrable at zero. Indeed, writing
$\mathcal Q_t=\int_0^t S(2s)\dd s$, we have, for every unit
eigenvector $e$ with $Le=\lambda e$,
\[
 |\mathcal Q_t^{-1/2}S(t)L^{1/2}e|
 \ge \sqrt2\,e^{-2}\lambda,\qquad
 1/\lambda\le t\le2/\lambda .
\]
One can choose infinitely many disjoint intervals of this form.
We therefore estimate the weighted gradient in $L^2$ with
respect to the occupation measure of the process started at $x$.
Fix $x,a\in H$ and $T>0$. For $f\equiv a$ the solution from $x$
and its occupation measure are
\[
 Y_t=S(t)x+L^{-1/2}(I-S(t))a+Z(t),\qquad
 \mu(\dd t,\dd y)=\dd t\,\Law(Y_t)(\dd y),
\]
where $Z$ is as in Lemma~\ref{le:paths}. Denote the semigroups of $Y$
and $Y^m=\Pi_mY$ by $P_t^a$ and $P_t^{a,m}$ and the occupation measure
of $Y^m$ by $\mu_m$. For $g\in C_c^\infty((0,T)\times E_m)$ set
$
 U(u,y)=\RR_m g(u,y)=\int_u^T P_{s-u}^{a,m}g(s,\cdot)(y)\dd s .
$
By the affine transition formula, $U$ has bounded first and second spatial
derivatives and is a classical solution with terminal value $U(T,\cdot)=0$ of
\begin{equation}\label{eq:backward}
 (\partial_u+\mathcal L_m^a)U=-g,\qquad
 \mathcal L_m^a=\tfrac12\Delta+\ip{-L_m y+L_m^{1/2}\Pi_m a}{D_y}.
\end{equation}

Splitting $[u,s]$ at its midpoint yields a weighted gradient bound uniform in $m$.

\begin{lemma}\label{le:addgrad}
For every such $g$,
\begin{equation}\label{eq:addgrad}
 \int_0^T\E|L_m^{1/2}D_y U(u,Y^m_u)|^2\dd u
 \le 2\int_0^T \mathrm{Var}\big(g(s,Y_s^m)\big)\dd s
 \le 2\norm{g}_{L^2(\mu_m)}^2 .
\end{equation}
On $H$ put $\RR\varphi(u,y)=\int_u^T P_{s-u}^a\varphi(s,\cdot)(y)\dd s$.
For the lift $\widetilde g(s,y)=g(s,\Pi_m y)$,
\begin{equation}\label{eq:intro-est}
 \|L^{1/2}D_y\RR\widetilde g\|_{L^2(\mu;H)}\le\sqrt2\|\widetilde g\|_{L^2(\mu)}.
\end{equation}
The constant $\sqrt2$ is optimal uniformly in the spectrum,
dimension and time horizon.
\end{lemma}

\begin{proof}
Write $P_t=P_t^{a,m}$ and $g_s=g(s,\cdot)$. At the midpoint
$r=(u+s)/2$, differentiation of $P_{s-u}=P_{r-u}P_{s-r}$ yields
\[
 D_yP_{s-u}g_s=S(r-u)P_{r-u}(D_yP_{s-r}g_s).
\]
For each unit vector $v\in E_m$,
\[
 \int_u^T |L_m^{1/2}S(r-u)v|^2\dd s
 =1-|S((T-u)/2)v|^2\le1 .
\]
Hence, by Cauchy--Schwarz and Jensen's inequality,
\begin{align*}
 |L_m^{1/2}D_yU(u,y)|^2
 &=\sup_{|v|=1}\left|\int_u^T
 \ip{P_{r-u}(D_yP_{s-r}g_s)(y)}{L_m^{1/2}S(r-u)v}\dd s\right|^2\\
 &\le\int_u^T P_{r-u}(|D_yP_{s-r}g_s|^2)(y)\dd s .
\end{align*}
Integrate against $\mu_m$ and change variables $u=2r-s$ at fixed $s$.
By the Markov property the right side becomes
\[
 2\int_0^T\int_{s/2}^s\E|D_yP_{s-r}g_s(Y_r^m)|^2\dd r\dd s
 \le 2\int_0^T\mathrm{Var}(g_s(Y_s^m))\dd s ,
\]
by the It\^o isometry for the martingale $P_{s-r}g_s(Y_r^m)$ on
$[0,s]$. This proves \eqref{eq:addgrad}, and
$\RR\widetilde g(u,y)=U(u,\Pi_m y)$ implies \eqref{eq:intro-est}.

For sharpness take $H=\R$, $x=a=0$, $L=\lambda I$ and first
consider $g(s,y)=y$. Then
$\RR g(u,y)=\lambda^{-1}(1-e^{-\lambda(T-u)})y$ and
$\E|Y_s|^2=(1-e^{-2\lambda s})/(2\lambda)$. The ratio of the
squared norms in \eqref{eq:intro-est} is
\[
 \frac{2\int_0^T(1-e^{-\lambda(T-u)})^2\dd u}
      {\int_0^T(1-e^{-2\lambda s})\dd s}
 \longrightarrow 2\qquad(\lambda T\to\infty) .
\]
For fixed $\lambda,T$ take $g_R(s,y)=\chi_R(s)y\psi(y/R)$ with
smooth cutoffs $0\le\chi_R,\psi\le1$ compactly supported in
$(0,T)$ and $\R$, respectively. Choose $\chi_R\to1$ pointwise in
$(0,T)$ and $\psi=1$ near zero. Then $\partial_yg_R\to1$ and
$|\partial_yg_R|\le1+\sup_z|z\psi'(z)|$. Since
\[
 \partial_y\RR g_R(u,y)
  =\int_u^T e^{-\lambda(s-u)} P_{s-u}^0
                      (\partial_y g_R(s,\cdot))(y)\dd s ,
\]
dominated convergence applies to both norms as $R\to\infty$.
We may therefore remove the cutoffs before letting $\lambda T\to\infty$.

\end{proof}

We next extend \eqref{eq:intro-est} to $L^2(\mu)$.
For $g\in L^2(\mu)$, the conditional expectations of $g$ under
$\mu/T$ given time and the first $m$ coordinates converge to
$g$ in $L^2(\mu)$. Smooth approximation in $L^2(\mu_m)$ thus proves
density of the lifts in $L^2(\mu)$. A finite sum of lifts has
compact time support and bounded spatial derivatives on a common
$E_m$, but need not have compact spatial support there. Applying
spatial cutoffs on $E_m$ and passing to the limit as above extends
\eqref{eq:intro-est} to such sums. Consequently
$g\mapsto L^{1/2}D_y\RR g$ extends continuously from their span
to $L^2(\mu)$.

\subsection{Borel perturbations and localization}\label{sec:unique}

For $f=a+b$ with bounded Borel $b$, Girsanov's theorem yields
an occupation density $r_m\in L^2(\mu_m)$ for $\Pi_m X$.
By \eqref{eq:addgrad}, $\|r_m-1\|_{L^2(\mu_m)}\le
\sqrt2\,\|b\|_\infty\|r_m\|_{L^2(\mu_m)}$ for all $m$.

\begin{proposition}\label{pr:small}
Let $\gamma=1/2$ and $f=a+b$, where $a\in H$ and $b:H\to H$
is Borel with $\delta=\sup_{y\in H}|b(y)|<1/\sqrt2$. For each
$x\in H$, \eqref{eq:model} has a weak mild solution unique in law.
On every finite interval $[0,T]$ its occupation measure
$\nu(\dd t,\dd y)=\dd t\,\Law(X_t)(\dd y)$ satisfies
\begin{equation}\label{eq:density}
 \nu\ll\mu,\qquad
 \norm{\frac{\mathrm d\nu}{\mathrm d\mu}}_{L^2(\mu)}
 \le \sqrt{\frac{T}{1-2\delta^2}},
\end{equation}
where $\mu$ is the occupation measure for $f\equiv a$ from the
same point $x$.
\end{proposition}

\begin{proof}
We first establish the occupation density estimate
\eqref{eq:density} for any solution. We then use this estimate
to prove uniqueness in law in Step~2 and to construct
a weak solution by approximation in Step~3.

\par\smallskip\noindent
\textup{\textbf{Step~1.}}\enspace
Since the projected perturbation still depends on the full
state, we apply Girsanov's theorem in the original filtration.
We estimate the projected densities uniformly in the dimension
and recover the full density by martingale convergence.
Fix any solution on $[0,T]$ and let $\nu_m$ be the image of
$\nu$ under $(t,y)\mapsto(t,\Pi_m y)$. With $W^m=\Pi_m W$,
\begin{equation}\label{eq:proj}
 \mathrm d(\Pi_m X_t)=(-L_m\Pi_m X_t+L_m^{1/2}\Pi_m a+\theta_t)\dd t
       +\mathrm d W_t^m,\qquad \theta_t=L_m^{1/2}\Pi_m b(X_t).
\end{equation}
Since $X$ is continuous and adapted and $b$ is Borel, $\theta$
is predictable in the original filtration. Also
$|\theta_t|\le\sqrt{\lambda_m}\delta$. With $\mathcal E$ denoting
the stochastic exponential, set
\[
 \mathrm d\mathbb Q_m=
 \mathcal E\left(-\int_0^\cdot\ip{\theta_s}{\dd W^m_s}\right)_T\dd\PP .
\]
By Girsanov's theorem, $\widehat W^m=W^m+\int_0^\cdot\theta_s\dd s$
is Brownian under $\mathbb Q_m$, so $\Pi_m X$ has the law of
$Y^m$. For $R_m=\mathrm d\PP/\mathrm d\mathbb Q_m$,
\[
 R_m^2=\mathcal E\left(2\int_0^\cdot\ip{\theta_s}{\dd\widehat W_s^m}
         \right)_T \exp\left(\int_0^T|\theta_s|^2\dd s\right).
\]
Boundedness of $\theta$ ensures Novikov's condition for both
exponentials. Under $(\dd t/T)\otimes\mathbb Q_m$ the pair
$(t,\Pi_m X_t)$ has law $\mu_m/T$, whereas under
$(\dd t/T)\otimes\PP$ its law is $\nu_m/T$. It follows that
$\nu_m\ll\mu_m$ and the density $r_m$ satisfies
\[
 r_m(t,\Pi_m X_t)=\E_{(\dd t/T)\otimes\mathbb Q_m}
                 [R_m\mid t,\Pi_m X_t].
\]
Put $A_m=\|r_m\|_{L^2(\mu_m)}$. By Jensen's inequality,
\[
 A_m^2\le T\E_{\mathbb Q_m}R_m^2\le Te^{T\lambda_m\delta^2}<\infty .
\]

To estimate $A_m$ uniformly, take $g\in C_c^\infty((0,T)\times E_m)$
and put $\Psi_m g=L_m^{1/2}D_y\RR_m g$. Under $\PP$ apply
It\^o's formula to $U(t,\Pi_m X_t)$ with $U=\RR_m g$.
The stochastic integrand is bounded, $U(T,\cdot)=0$ and
$U(0,\Pi_m x)=\mu_m g$. Thus \eqref{eq:proj} and
\eqref{eq:backward} imply
\begin{equation}\label{eq:occupation}
 \nu_m g-\mu_m g=\int\ip{b(y)}{\Psi_m g(t,\Pi_m y)}\nu(\dd t,\dd y).
\end{equation}
By Cauchy--Schwarz and Lemma~\ref{le:addgrad},
\begin{align*}
 |\nu_m g-\mu_m g|
 &\le\delta\int|\Psi_m g|r_m\dd\mu_m
 \le \delta A_m\|\Psi_m g\|_{L^2(\mu_m)}\\
 &\le\sqrt2\delta A_m\|g\|_{L^2(\mu_m)} .
\end{align*}
By density, $\|r_m-1\|_{L^2(\mu_m)}\le\sqrt2\delta A_m$.
Since $\nu_m$ and $\mu_m$ both have mass $T$, $r_m-1$ is
orthogonal to constants. Consequently
\[
 A_m^2=T+\|r_m-1\|_{L^2(\mu_m)}^2\le T+2\delta^2 A_m^2.
\]
As $2\delta^2<1$, this bounds $A_m^2$ by $T/(1-2\delta^2)$.
Let $\mathcal G_m=\sigma(t,\Pi_m y)$ on $[0,T]\times H$ and
$\widetilde r_m(t,y)=r_m(t,\Pi_m y)$. For $k\ge m$,
\[
 \int_C\widetilde r_k\dd\mu=\nu(C)=\int_C\widetilde r_m\dd\mu
 \qquad(C\in\mathcal G_m).
\]
Thus $(\widetilde r_m)$ is an $L^2$-bounded martingale under
$\mu/T$. Its $L^2$ limit represents $\nu$ because the increasing
$\sigma$-fields generate the Borel $\sigma$-field. In finite
dimension we stop at the last coordinate. This proves
\eqref{eq:density}.

\noindent\textup{\textbf{Step~2.}}\enspace
For two solutions from $x$, let $q$ be the difference of the
densities in \eqref{eq:density}. Write $\Psi$ for the bounded
extension of $L^{1/2}D_y\RR$ in Section~\ref{sec:estimate}.
For each lift $\widetilde g(t,y)=g(t,\Pi_m y)$ as in Lemma~\ref{le:addgrad},
$\Psi\widetilde g(t,y)=\Psi_m g(t,\Pi_m y)$. Subtracting
\eqref{eq:occupation} for the two solutions yields
\[
 \int vq\dd\mu=\int q\,\ip{b}{\Psi v}\dd\mu
\]
first for $v=\widetilde g$ and then, by density, for all
$v\in L^2(\mu)$. Taking $v=q$ and using \eqref{eq:intro-est},
we obtain
\[
 \|q\|_{L^2(\mu)}^2
 \le\delta\|q\|_{L^2(\mu)}\|\Psi q\|_{L^2(\mu;H)}
 \le\sqrt2\,\delta\|q\|_{L^2(\mu)}^2 .
\]
Thus $q=0$ since $\sqrt2\,\delta<1$. For each $\varphi\in C_b(H)$
the functions $t\mapsto\E\varphi(X_t)$ therefore agree almost
everywhere and, by continuity, everywhere.

This proves uniqueness of the one-time marginals for every
initial state. Suppose the joint laws at $t_1<\cdots<t_j$ agree.
Condition both laws on these observations. For almost every value
under their common law, both conditional laws of the remaining
segment solve the equation from the last observed state by
Section~\ref{sec:canonical}. Their marginals at $t_{j+1}-t_j$
agree. Integrating over the observations proves the induction
step. The finite-dimensional laws determine the law on $\mathcal X_T$.

\noindent\textup{\textbf{Step~3.}}\enspace
To construct a solution for Borel $b$, introduce the probability
measure
\[
 \bar\mu(\dd y)=\int_0^\infty e^{-t}\Law(Y_t)(\dd y)\dd t .
\]
Choose continuous $b_n$ with $\|b_n\|_\infty\le\delta$ tending to
$b$ in $L^2(\bar\mu;H)$, by approximating simple functions and
projecting onto the closed ball of radius $\delta$. For every $T$,
\[
 \norm{b_n-b}_{L^2(\mu;H)}^2
   \le e^T\norm{b_n-b}_{L^2(\bar\mu;H)}^2\longrightarrow0 .
\]
By Proposition~\ref{pr:exist} there are global solutions for
$f_n=a+b_n$. Uniform boundedness of $f_n$ and Lemma~\ref{le:paths}
imply tightness of their laws on $C_{\mathrm{loc}}([0,\infty),H)$.
Along a weakly convergent subsequence write $\nu^{(n)}$ and
$\nu_*$ for the occupation measures on $[0,T]\times H$ under
the approximating laws and the limiting law, respectively.
For $\varphi\in C_b([0,T]\times H)$ the functional
$\omega\mapsto\int_0^T\varphi(t,\omega(t))\dd t$ is bounded and
continuous. Hence by Step~1,
\[
 |\nu_*\varphi|=\lim_n|\nu^{(n)}\varphi|
 \le \sqrt{T/(1-2\delta^2)}\,\norm\varphi_{L^2(\mu)} .
\]
By density and the Riesz representation theorem on $L^2(\mu)$
there is $r_*\in L^2(\mu)$ with $\nu_*\varphi=\mu(r_*\varphi)$ for all bounded continuous tests.
These tests determine finite measures, so
$\nu_*=r_*\mu$ satisfies \eqref{eq:density} before the limit
has been identified as a solution.

Fix $m,\theta,s,t$ and a bounded continuous past cylinder
test $F$ in \eqref{eq:tests}. For a bounded Borel map $c$ set
\[
 H_c=F\left(\exp\{i\ip{\theta}{M^{a+c,m}(t)-M^{a+c,m}(s)}\}
              -e^{-|\theta|^2(t-s)/2}\right).
\]
Write $P_n$ for the approximating laws and $P_*$ for their
weak limit. For $P=P_n$ or $P=P_*$, \eqref{eq:density} implies
\begin{align*}
 |\E_P(H_c-H_d)|
 &\le\|F\|_\infty|\theta|\sqrt{\lambda_m}\,
        \E_P\int_s^t|c(X_u)-d(X_u)|\dd u\\
 &\le C\|c-d\|_{L^2(\mu;H)},
\end{align*}
where $C$ is independent of $n,c,d$. Since $H_{b_k}$ is
bounded and continuous for fixed $k$ and $\E_{P_n}H_{b_n}=0$,
\begin{align*}
 |\E_{P_*}H_b|
 &\le |\E_{P_*}(H_b-H_{b_k})|
       +\limsup_{n\to\infty}|\E_{P_n}(H_{b_k}-H_{b_n})|\\
 &\le 2C\|b-b_k\|_{L^2(\mu;H)}\longrightarrow0
       \qquad(k\to\infty).
\end{align*}
The initial state is preserved by weak convergence.
Hence \eqref{eq:tests} identifies $P_*$ as a solution law.
\end{proof}

For continuous $f$, we apply
Proposition~\ref{pr:small} with $a=f(z)$ to a bounded
coefficient that agrees with $f$ near $z$.

\begin{proof}[Proof of Theorem~\ref{th:main}(i)]
Let $\gamma=1/2$ and suppose only that $f$ is continuous.
Fix $0<\delta<1/\sqrt2$.
For $z\in H$ set
\[
 a=f(z),\qquad
 f^z(y)=a+
 \frac{\delta(f(y)-a)}{\max\{\delta,|f(y)-a|\}}.
\]
Then $f^z$ is continuous, $\|f^z-a\|_\infty\le\delta$ and
$f^z(y)=f(y)$ whenever $|f(y)-a|\le\delta$. By Proposition~\ref{pr:small}, for each
time step $h>0$ and starting point $y\in H$ there is a unique solution law $Q^z_y$ on
$\mathcal X_h$ for $f^z$ from $y$. For fixed $z$ the map
$y\mapsto Q^z_y$ is weakly continuous by Proposition~\ref{pr:exist}
and uniqueness, hence is a Borel kernel.

Consider a solution $X$ from $z$ with coefficient $f$. We determine
its law restricted to
\begin{equation}\label{eq:good}
 G_z=\left\{w\in\mathcal X_h:\sup_{0\le t\le h}|f(w(t))-f(z)|<\delta\right\}.
\end{equation}
Stop $X$ on $[0,h]$ at the first time $\tau$ when $|f(X_t)-f(z)|\ge\delta$,
taking $\tau=h$ if there is no hit. Given the original path,
sample $V$ with law $Q^z_{X_\tau}$ and concatenate $X$ through $\tau$
with $V$ up to $h-\tau$. Denote the resulting path by $\widehat X$.
Both the kernel and concatenation are Borel.
For $c\in\{f,f^z\}$, let $M^{c,m}$ denote the vector of
the first $m$ residuals in \eqref{eq:residual} with coefficient $c$.
For $\theta\in\R^m$ put
\[
 N_t^c(w)
 =\exp\left\{i\ip{\theta}{M^{c,m}(t)(w)}
             +\frac12|\theta|^2t\right\}.
\]
Since $f^z=f$ up to $\tau$,
\[
 N_t^{f^z}(\widehat X)=N_{t\wedge\tau}^f(X)N_{(t-\tau)^+}^{f^z}(V).
\]
For $s<t$ and a bounded test $F$ of the path through $s$, condition
on $X$. On $\{\tau\le s\}$ the martingale property under $Q^z_{X_\tau}$
ensures the tested increment has conditional mean zero. On $\{\tau>s\}$,
$F(\widehat X)=F(X)$ and the last factor has conditional mean one.
Thus
\[
 \E[F(\widehat X)(N_t^{f^z}-N_s^{f^z})(\widehat X)]
 =\E[\ind_{\{\tau>s\}}F(X)(N_{t\wedge\tau}^f-N_s^f)(X)]=0
\]
by optional sampling. By \eqref{eq:tests} and uniqueness for $f^z$,
$\Law(\widehat X)=Q^z_z$. Any hit, even at $h$, excludes both paths
from $G_z$. Without a hit the paths agree on $[0,h]$. Consequently
\[
 \PP(X\in B\cap G_z)=Q^z_z(B\cap G_z)
 \qquad(B\in\mathcal B(\mathcal X_h)).
\]

Fix $T>0$ and put $h=T/n$. On $\mathcal X_T$ set
\[
 V_j(s)=X_{jh+s}\quad(0\le s\le h),\qquad
 A_0=\mathcal X_T,\qquad
 A_{j+1}=A_j\cap\{V_j\in G_{X_{jh}}\},\quad 0\le j<n .
\]
For two solution laws $P_i$ from $x$, write
\[
 \rho_{i,j}(B)=P_i(A_j\cap\{X|_{[0,jh]}\in B\})
\]
and let $K_{i,j}(w,\dd v)$ be the conditional law of $V_j$
given the past $w$ through $jh$ under $P_i$.
Suppose $\rho_{1,j}=\rho_{2,j}=\rho_j$, as holds for $j=0$.
Since $\rho_j$ is dominated by both past laws, Section~\ref{sec:canonical} and
the preceding comparison imply, for $\rho_j$-almost every $w$,
\[
 K_{1,j}(w,\cdot\cap G_{w(jh)})
 =K_{2,j}(w,\cdot\cap G_{w(jh)}).
\]
Write $w\star v$ for the path obtained by continuing $w$ at $jh$
with $w(jh)+v(\cdot)-v(0)$. This map is continuous, and
$v(0)=w(jh)$ almost surely under either kernel for $\rho_j$-almost
every $w$. Since $A_j$ depends only on the past through $jh$,
for every Borel $B\subseteq\mathcal X_{(j+1)h}$,
\[
 \rho_{i,j+1}(B)=\int \rho_j(\dd w)
       \int_{G_{w(jh)}}\ind_B(w\star v)\,K_{i,j}(w,\dd v).
\]
The set $\{(w,v):v\in G_{w(jh)}\}$ is Borel. Hence the two integrals
agree without any measurability assumption on $z\mapsto Q^z_z$.
By induction $P_1$ and $P_2$ agree on $A_n$. As $n\to\infty$, uniform continuity of $f(X_\cdot)$
on $[0,T]$ implies $\ind_{A_n}\to1$ on every path.
Bounded convergence proves uniqueness.

Existence under linear growth follows from
Proposition~\ref{pr:exist}. For $0\le\gamma<1/2$ replace $f$ in
the half-power equation by $L^{\gamma-1/2}f$. The operator
$L^{\gamma-1/2}$ is bounded, so this preserves continuity and
linear growth when assumed. The two mild formulas coincide.
\end{proof}

\subsection{The heat equation with a continuous flux}\label{sec:flux}
For the heat equation in Section~\ref{sec:intro}, we verify
\ref{hyp:f} for $f(u)=L^{-1/2}\partial_\xi h(u)$ whenever
$h:\R\to\R$ is continuous and has at most linear growth.
For $v,w\in L^2(0,\pi)$,
\[
 \big|\ip{L^{-1/2}\partial_\xi v}{w}\big|
 =\big|\ip{v}{\partial_\xi L^{-1/2}w}\big|\le |v|\,|w|
\]
by duality, since $L^{-1/2}w\in H^1_0(0,\pi)$ and
$|\partial_\xi L^{-1/2}w|=|w|$. If $u_j\to u$ in $L^2$, then
$h(u_j)\to h(u)$ in measure. Since $|u_j|^2\to |u|^2$ in $L^1$,
linear growth makes $|h(u_j)|^2$ uniformly integrable. Vitali's
theorem yields $L^2$ convergence, so \ref{hyp:f} holds and
Theorem~\ref{th:main}(i) applies.

For instance, take $h(0)=0$ and $h(z)=1/\log(e+|z|^{-1})$ for
$z\ne0$. For any nondegenerate interval $I\Subset(0,\pi)$ we have
$c_I=|L^{-1/2}\partial_\xi\ind_I|>0$. On every ball $U$ about zero,
for all small $r>0$,
\[
 \omega_{f,U}(r)\ge |f(r|I|^{-1/2}\ind_I)-f(0)|
       =\frac{c_I}{\log(e+|I|^{1/2}/r)} .
\]
Thus Theorem~\ref{th:main}(i) applies even though
\eqref{eq:dinicond} fails.

\subsection{A midpoint estimate for dissipative flows}\label{app:general}

The proof of Theorem~\ref{th:main}(i) used the affine flow only.
To see which features of that flow are essential, we extend the argument of Lemma~\ref{le:addgrad} to a nonlinear
drift. The derivative of the flow now replaces $S(r-u)$, and its
energy inequality replaces the spectral identity. The two factors
in the midpoint decomposition need not be independent.

Let $E$ be a finite-dimensional real Hilbert space and $K$ the
same vector space with a second Hilbert norm. Gradients refer
to the inner product of $E$, and adjoints to the inner products
of the indicated spaces. Let $U$ be a separable Hilbert space.
Suppose that $G:U\to E$ is bounded and linear and that some
linear map $R:E\to U$ and $c_0>0$ satisfy
\begin{equation}\label{eq:inverse}
 GR=I,\qquad |Rv|_U^2\le c_0^{-1}|v|_K^2\qquad(v\in E).
\end{equation}
For instance, let $J:K\to E$ be the identity embedding. If
$GG^*\ge c_0JJ^*$, then $GG^*$ is invertible and we can take
$R=G^*(GG^*)^{-1}$. Indeed, for $w=(GG^*)^{-1}v$,
\[
 |Rv|_U^2=\ip{v}{w}_E
 \le |v|_K|J^*w|_K\le c_0^{-1/2}|v|_K |Rv|_U .
\]
More generally, suppose $K,E$ are isometric subspaces of
$\widetilde K,\widetilde E$ and $\widetilde J:\widetilde K\to\widetilde E$
is a bounded extension of $J$. Since $J^*w$ is the orthogonal
projection of $\widetilde J^*w$ onto $K$ for $w\in E$, it suffices
that $|G^*w|_U^2\ge c_0|\widetilde J^*w|_{\widetilde K}^2$.

Let $A:E\to E$ be smooth with derivatives of polynomial growth.
Assume that for some $c_1>0$ and $C_1\ge0$,
\begin{equation}\label{eq:diss}
 2\ip{DA(y)v}{v}_E
 \le C_1|v|_E^2-c_1|v|_K^2\qquad(y,v\in E).
\end{equation}
Consider $\mathrm dY_t=A(Y_t)\dd t+G\dd W_t$ from a fixed point,
where $W$ is cylindrical on $U$. Denote the transition semigroup
by $P_t$ and the occupation measure on $[0,T]\times E$ by
$\mu(\dd t,\dd y)=\dd t\,\Law(Y_t)(\dd y)$.

\begin{lemma}\label{le:general}
Assume \eqref{eq:inverse} and \eqref{eq:diss}. For $g\in C_c^\infty((0,T)\times E)$ set
$\RR g(u,y)=\int_u^T P_{s-u}g(s,\cdot)(y)\dd s$. Then
\begin{equation}\label{eq:general}
 \norm{D_y\RR g}_{L^2(\mu;E)}^2
 \le \frac{4 e^{C_1T}}{c_0 c_1}\int_0^T\mathrm{Var}(g(s,Y_s))\dd s .
\end{equation}
\end{lemma}

\begin{proof}
Write $Z_t=\int_0^tG\dd W_s$, an $E$-valued Brownian motion
with covariance $GG^*$ at time one. Integrating \eqref{eq:diss}
along the segment from $Z_t$ to $Y_t$, we obtain
\[
 \frac{\dd}{\dd t}|Y_t-Z_t|_E^2
 =2\ip{A(Y_t)}{Y_t-Z_t}_E
 \le (C_1+1)|Y_t-Z_t|_E^2+|A(Z_t)|_E^2.
\]
The random ordinary differential equation for $Y-Z$ therefore
has a unique global solution, and all moments of
$\sup_{t\le T}|Y_t|_E$ grow at most polynomially in the initial
state. Let $J_{u,r}$ be the derivative of the flow from $u$ to
$r$ along $Y$. Pathwise differentiation yields
$\partial_rJ_{u,r}=DA(Y_r)J_{u,r}$ with $J_{u,u}=I$.
Applying \eqref{eq:diss} to $J_{u,r}v$, we find
\begin{equation}\label{eq:flow}
 e^{-C_1(r-u)}|J_{u,r}v|_E^2+
 c_1\int_u^r e^{-C_1(t-u)}|J_{u,t}v|_K^2\dd t
 \le |v|_E^2.
\end{equation}
With $J_{t,r}$ evaluated along the same trajectory, the second
variation in directions $v,w$ is
\[
 \int_u^r J_{t,r}D^2A(Y_t)[J_{u,t}v,J_{u,t}w]\dd t .
\]
By \eqref{eq:flow} and polynomial growth its moments have polynomial
bounds in the initial state. The flow and both variations are
pathwise continuous in time and the initial state. The moment
bounds justify differentiation under the expectation and imply
joint continuity of the first two spatial derivatives of $P_t h$
for $h\in C_c^\infty(E)$. Writing $\mathcal L$ for the generator,
we obtain by Dynkin's formula, the semigroup property and
It\^o's formula for $P_t h$ on $[0,\epsilon]$,
\[
 \partial_tP_t h=P_t\mathcal L h
 =\lim_{\epsilon\downarrow0}
       \frac{P_\epsilon(P_t h)-P_t h}{\epsilon}
 =\mathcal L P_t h .
\]

Fix $s$ and set $v_r^s=P_{s-r}g(s,\cdot)$ for $r\le s$.
Since $Y_0$ is deterministic, the backward equation and It\^o's
formula yield
\[
 g(s,Y_s)-\E g(s,Y_s)=\int_0^s\ip{G^*D_y v_r^s(Y_r)}{\dd W_r}_U,
\]
and hence by the It\^o isometry
\begin{equation}\label{eq:generalisometry}
 \E\int_0^s |G^*D_y v_r^s(Y_r)|_U^2\dd r
 =\mathrm{Var}(g(s,Y_s)).
\end{equation}

For $0\le u<s\le T$ take $r=(u+s)/2$. Differentiating
$v_u^s=P_{r-u}v_r^s$ at a deterministic state and then using
independence of the noise increments after $u$, we obtain
\[
 D_yv_u^s(Y_u)=\E\big[J_{u,r}^*D_yv_r^s(Y_r)\mid\FF_u\big].
\]
Thus for any bounded progressively measurable $E$-valued process
$h$, by $GR=I$,
\begin{align}
 \E\ip{D_yv_u^s(Y_u)}{h_u}_E
 &=\E\ip{D_yv_r^s(Y_r)}{J_{u,r}h_u}_E \notag\\
 &=\E\ip{G^*D_yv_r^s(Y_r)}{R J_{u,r}h_u}_U .
 \label{eq:twotimes}
\end{align}
On $\Delta_T=\{0<u<s<T\}$ we change variables $u=2r-s$ at
fixed $s$ for the first factor and $s=2r-u$ at fixed $u$ for the
second. By \eqref{eq:generalisometry} and
\eqref{eq:inverse}, \eqref{eq:flow}, respectively,
\begin{align*}
 \E\iint_{\Delta_T}|G^*D_y v_r^s(Y_r)|_U^2\dd u\dd s
 &=2\E\int_0^T\int_{s/2}^s |G^*D_y v_r^s(Y_r)|_U^2\dd r\dd s\\
 &\le 2\int_0^T\mathrm{Var}(g(s,Y_s))\dd s,
 \end{align*}
 and 
 \begin{align*}
 \E\iint_{\Delta_T}|R J_{u,r}h_u|_U^2\dd u\dd s
 &=2\E\int_0^T\int_u^{(T+u)/2}|R J_{u,r}h_u|_U^2\dd r\dd u\\
 &\le \frac{2 e^{C_1T}}{c_0c_1}\E\int_0^T |h_u|_E^2\dd u .
\end{align*}
Take $h_u=D_y\RR g(u,Y_u)$, which is progressive and bounded
by \eqref{eq:flow}. Integrating \eqref{eq:twotimes} over
$\Delta_T$ and applying Cauchy--Schwarz, we conclude that
\[
 \E\int_0^T|h_u|_E^2\dd u
 \le\left(\frac{4e^{C_1T}}{c_0c_1}
 \int_0^T\mathrm{Var}(g(s,Y_s))\dd s\right)^{1/2}
 \left(\E\int_0^T|h_u|_E^2\dd u\right)^{1/2}.
\]
This proves \eqref{eq:general}.
\end{proof}

The weight $L_m^{1/2}$ in \eqref{eq:addgrad} arises from the choice
of inner product in Lemma~\ref{le:general}. On $E_m$ take
\[
 |v|_E=|L_m^{-1/2}v|,\qquad |v|_K=|v|,\qquad
 A(y)=-L_m y+L_m^{1/2}\Pi_m a .
\]
Use $E_m$ with its original norm as the noise space and set $G=R=I$.
Then $2\ip{DA(y)v}{v}_E=-2|v|^2$, so $c_0=1$, $c_1=2$ and $C_1=0$
are admissible. For the potential $\RR_m g$ of Section~\ref{sec:estimate},
the gradient in the new inner product is $D_y^E\RR_m g=L_mD_y\RR_m g$,
whence $|D_y^E\RR_m g|_E=|L_m^{1/2}D_y\RR_m g|$.
Thus \eqref{eq:general} reduces to \eqref{eq:addgrad}.

\section{Reference diffusions and pathwise uniqueness at the half power}\label{sec:ref}

Assume \ref{hyp:L}. The comparison at $\gamma=1/2$ under the
Dini condition rests on a distinction between operator and vector
bounds. Although $\|L^{1/2}S(t)\|$ need not be square integrable
at zero, for each $z\in H$ the spectral theorem yields
\[
 \int_0^\infty |L^{1/2}S(t)z|^2\dd t=\tfrac12|z|^2 .
\]
Convolving in time before applying the It\^o isometry lets us
use this identity on each column. Lemma~\ref{le:stopconv} then
requires only time integrability of a Hessian bound. We use this
lemma again in Section~\ref{sec:criticalstrong} with a different kernel.

On $E_m$ write $A=L_m$, $S_m(t)=e^{-tA}$ and $W^m=\Pi_m W$.
For derivatives we use the operator norm unless we indicate the
Hilbert--Schmidt norm by $\|\cdot\|_{\rm HS}$. At fixed $m$ we may
use bounds depending on the dimension and spectrum to differentiate
and interchange integrals. The bounds used to compare solutions
will be uniform in both.

\subsection{Approximation and derivative estimates}\label{app:derivatives}

We approximate the coefficient at a prescribed spatial scale
and estimate the derivatives of the resulting transition operators.
Under \eqref{eq:jaccond}, the constants in
\eqref{eq:jac}--\eqref{eq:belw} depend only on $\gamma$.

For a bounded map $F$ between Hilbert spaces write
$\omega_F(r)=\sup_{|y-z|\le r}|F(y)-F(z)|$.
Fix $R>0$. If $d=|y-z|\ge R$, subdivision of the segment into
$\lceil d/R\rceil$ equal parts yields
$|F(y)-F(z)|\le 2d\,\omega_F(R)/R$.
Restrict $F$ to a maximal $R$-separated set, extend it with this
Lipschitz constant by Kirszbraun's theorem and project its values
onto the closed ball of radius $\|F\|_\infty$ about zero.
The resulting map $F_R$ agrees with $F$ on the set. Since each
point lies within $R$ of the set,
\[
 \|F_R\|_\infty\le\|F\|_\infty,\qquad
 \|F-F_R\|_\infty\le3\omega_F(R),\qquad
 \operatorname{Lip}(F_R)\le2\omega_F(R)/R .
\]
In finite dimensions convolve $F_R$ with a smooth probability
density supported in $\overline B(0,R)$. The additional error
is at most $R\operatorname{Lip}(F_R)$. Thus the convolution $b$
is smooth and bounded with all derivatives bounded, and
\begin{equation}\label{eq:net}
 \|F-b\|_\infty\le 5\omega_F(R),\qquad
 \|Db\|_\infty\le 2\omega_F(R)/R .
\end{equation}

Let $1/2\le\gamma<1$. On $[0,T]$ let $b_u\colon E_m\to E_m$
be piecewise constant in time with finitely many pieces and
smooth and bounded in space with all derivatives bounded.
For $0\le a\le t\le T$, let $R_{a,t}$ denote the transition
operator from time $a$ to time $t$ of
\[
 \mathrm dY_u=(-AY_u+A^\gamma b_u(Y_u))\dd u+\mathrm dW_u^m,
 \qquad Y_a=y .
\]
Write $J_{u,v}$ for the first variation from $u$ to $v$ along $Y$.
After subtracting the noise, successive differentiation of the
random ordinary differential equation and Gronwall's inequality
bound the spatial derivatives of every positive order at fixed $m$.
For a smooth bounded scalar or vector test $G$ with bounded
derivatives, differentiation under the expectation is therefore
valid. By continuity of the flow and its spatial derivatives
in the starting time, $R_{u,t}G$ and its spatial derivatives
are continuous even at the switching times.

On each interval of constancy write $\mathcal L_u$ for
the generator. For $[u,u+\epsilon]$ in its interior and $u+\epsilon<t$, the
transition identity and It\^o's formula imply
\[
 \frac{R_{u,t}G(y)-R_{u+\epsilon,t}G(y)}{\epsilon}
 =\frac1\epsilon\int_u^{u+\epsilon}
 R_{u,v}(\mathcal L_u R_{u+\epsilon,t}G)(y)\dd v
 \longrightarrow \mathcal L_u R_{u,t}G(y).
\]
The limit follows from the derivative bounds, linear growth of
the drift and the moment bounds for $Y$. The same limit from
the left proves the backward equation between switches.

Suppose that for a sufficiently small $c_\gamma>0$,
\begin{equation}\label{eq:jaccond}
 \sup_{0\le a<t\le T}(t-a)^\gamma
 \int_a^t(t-u)^{-\gamma}\|Db_u\|_\infty(u-a)^{-\gamma}\dd u
 \le c_\gamma .
\end{equation}
Then, pathwise,
\begin{equation}\label{eq:jac}
 \|J_{a,t}\|+(t-a)^\gamma\|J_{a,t}A^\gamma\|\le C_\gamma .
\end{equation}
Indeed, fix $a$ and put $B_i=\sup_{a<t\le T}(t-a)^i\|J_{a,t}A^i\|$
for $i=0,\gamma$. Both quantities are finite at fixed $m$.
Multiplying
\[
 J_{a,t}=S_m(t-a)+\int_a^t A^\gamma S_m(t-u)
                    Db_u(Y_u)J_{a,u}\dd u
\]
on the right by $A^i$ and using $\|A^iS_m(v)\|\le C_\gamma v^{-i}$,
we obtain
\[
 B_i\le C_\gamma+C_\gamma B_i
 \sup_{a<t\le T}\int_a^t(t-u)^{-\gamma}\|Db_u\|_\infty
                         \left(\frac{t-a}{u-a}\right)^i\dd u .
\]
Since the ratio is at least one, \eqref{eq:jaccond} bounds the
supremum by $c_\gamma$ in both cases. Taking $C_\gamma c_\gamma\le1/2$
proves \eqref{eq:jac}.

Under \eqref{eq:jaccond}, with $\ell=t-a$, we have
\begin{align}
 \sup_y\|DR_{a,t}G(y)\|_{\rm HS}
   &\le C\ell^{-1/2}\|G\|_\infty,\label{eq:bel}
   \end{align}
    and 
    \begin{align}
 \|DR_{a,t}G\,A^\gamma\|_\infty
   &\le C\ell^{-\gamma}
       \min\{\|DG\|_\infty,\ell^{-1/2}\|G\|_\infty\}.\label{eq:belw}
\end{align}
To prove these estimates, differentiate the transition identity
and apply the backward equation on each interval of constancy.
For $a<u<t$ we have
\begin{align*}
 D_hR_{a,t}G(y)=\E[DR_{u,t}G(Y_u)J_{a,u}h],\qquad
 \mathrm d\big(R_{u,t}G(Y_u)\big)=DR_{u,t}G(Y_u)\dd W_u^m .
\end{align*}
Put $c=a+\ell/2$. Since $R_{u,t}G(Y_u)$ is continuous across
switching times, the It\^o identities on the successive intervals
add without boundary terms. Averaging the derivative identity
over $[c,t]$ and using the It\^o isometry, we obtain
\begin{equation}\label{eq:belid}
 \begin{aligned}
 D_hR_{a,t}G(y)
 &=\frac2\ell\int_c^t\E[DR_{u,t}G(Y_u)J_{a,u}h]\dd u\\
 &=\frac2\ell\E\left[G(Y_t)
          \int_c^t\ip{J_{a,u}h}{\dd W_u^m}\right].
 \end{aligned}
\end{equation}
By Cauchy--Schwarz, the isometry and \eqref{eq:jac},
\[
 |D_hR_{a,t}G_i(y)|^2\le C\ell^{-1}|h|^2\E|G_i(Y_t)|^2 .
\]
Taking the supremum for each component before summing yields
\[
 \|DR_{a,t}G(y)\|_{\rm HS}^2
 =\sum_i\sup_{|h|=1}|D_hR_{a,t}G_i(y)|^2
 \le C\ell^{-1}\E|G(Y_t)|^2 .
\]
This proves \eqref{eq:bel}. With $A^\gamma h$ in place of $h$
in \eqref{eq:belid}, we have
$\|J_{a,u}A^\gamma\|\le C\ell^{-\gamma}$ throughout the integral
since $u-a\ge\ell/2$. Together with
$D_{A^\gamma h}R_{a,t}G(y)=\E[DG(Y_t)J_{a,t}A^\gamma h]$
and \eqref{eq:jac}, this proves \eqref{eq:belw}.

To estimate second derivatives without a uniform bound on
$D^2b_u$, we use the identity
\begin{align}
 D_hR_{a,t}G
 &=R_{a,t}(D_{S_m(t-a)h}G)+\int_a^t R_{a,u}\big[
       (DR_{u,t}G) A^\gamma Db_u\, S_m(u-a)h\big]\dd u .
 \label{eq:diffref}
\end{align}
Indeed, the fundamental matrix is invertible. Along each trajectory
$J_{u,t}=J_{a,t}J_{a,u}^{-1}$, so for almost every $u$,
\begin{align*}
 \partial_u J_{u,t}=-J_{u,t}(-A+A^\gamma Db_u(Y_u)),\qquad
 \partial_u\{J_{u,t}S_m(u-a)\}
       =-J_{u,t}A^\gamma Db_u(Y_u)S_m(u-a).
\end{align*}
Integrate the second identity from $a$ to $t$, multiply on the
left by $DG(Y_t)$ and take expectations. Conditioning in the
integral yields \eqref{eq:diffref}, since
\[
 \E[DG(Y_t)J_{u,t}\mid\mathcal F_u]=DR_{u,t}G(Y_u).
\]

\subsection{Comparison up to a stopping time}\label{sec:stopped}

For the localization in Section~\ref{sec:localstrong}, we need
a comparison up to a stopping time for the full range
$1/2\le\gamma<1$. Fix such a $\gamma$, $T>0$ and a bounded
continuous $f$. We complete the filtration and take versions
with continuous paths. Let $0\le\tau\le T$ be a stopping time.
Suppose that $X,Y$ are continuous adapted processes with
$X_0=Y_0$ on $\{\tau>0\}$ and that for each $m$ both $V=X,Y$
satisfy, with the same $W^m$,
\begin{equation}\label{eq:stoppedproj}
 \Pi_m V_{t\wedge\tau}=\Pi_m V_0+W^m_{t\wedge\tau}
 +\int_0^{t\wedge\tau}[-A\Pi_m V_v+A^\gamma\Pi_m f(V_v)]\dd v .
\end{equation}
For solutions on $[0,T]$ we may take
$\tau=T$ by \eqref{eq:residual}. Write
\[
 \chi_v=\ind_{\{v\le\tau\}},\qquad
 \|V\|_{2,\tau}^2=\E\int_0^T\chi_v|V_v|^2\dd v,
 \qquad \|U\|_{2,\tau,{\rm HS}}^2=\E\int_0^T\chi_v\|U_v\|_{\rm HS}^2\dd v .
\]
We identify processes equal $\dd v\,\dd\PP$-almost everywhere
on $0<v\le\tau$. Truncating the input after $\tau$ leaves a
causal convolution or a delay unchanged on this interval. Thus
the usual $L^2$ bounds hold in the stopped norms, with zero
extension to negative times. On $0<t\le\tau$ the initial and
noise terms cancel, so variation of constants in \eqref{eq:stoppedproj}
yields
\[
 |\Pi_m(X_t-Y_t)|\le
 2C_\gamma\|f\|_\infty\int_0^t(t-v)^{-\gamma}\dd v
 =\frac{2C_\gamma}{1-\gamma}\|f\|_\infty t^{1-\gamma}.
\]
Thus $\|X-Y\|_{2,\tau}<\infty$ by monotone convergence, with
no moment assumption on the common initial state.

Let $\mathcal P$ denote the predictable $\sigma$-field in
$(v,\omega)$. The matrix fields $U_s(v)$ used below are
continuous and adapted in $v$ for each time lag $s$. At fixed
$m$ the smooth flows ensure continuity in $s$ up to $s=0$.
Approximating $s$ on deterministic grids therefore yields the
product measurability in the following lemma. The estimate lets
us integrate in the lag $s$ before taking the second moment of
the stochastic integral.

\begin{lemma}\label{le:stopconv}
Let $\Lambda$ be a bounded Borel kernel on $[0,T]$ with values in
the linear operators on $E_m$. Suppose that for some $b\ge0$,
\[
 \int_0^T|\Lambda(w)z|^2\dd w\le b^2|z|^2,\qquad z\in E_m .
\]
For $h>0$ let $U_s(v)$ be a bounded matrix field measurable
with respect to $\mathcal B([0,h])\otimes\mathcal P$. Set
$
 M_u=\int_{(u-h)^+}^{u}\chi_v U_{u-v}(v)\dd W_v^m$ and $
 (\Lambda*M)_t=\int_0^t\Lambda(t-u)M_u\dd u.
$
These processes are well defined in $L^2(\mathrm{d}u\,\dd\PP)$
and $L^2(\mathrm{d}t\,\dd\PP)$, respectively, and
\[
 \|\Lambda*M\|_{2,\tau}
 \le b\int_0^{h\wedge T}\|U_s\|_{2,\tau,{\rm HS}}\dd s .
\]
\end{lemma}

\begin{proof}
Since $\{\tau<v\}=\bigcup_{q\in\mathbb Q\cap[0,v)}\{\tau\le q\}$,
$\chi$ is adapted and left-continuous, hence predictable.
Extend $\bar U_s(v)=\chi_v U_s(v)$ by zero for $s\notin[0,h]$.
The map $(u,v,\omega)\mapsto(u-v,v,\omega)$ is measurable from
$\mathcal B([0,T])\otimes\mathcal P$ to
$\mathcal B(\R)\otimes\mathcal P$ since the time coordinate
$v$ is predictable. Thus $G(u,v)=\bar U_{u-v}(v)$ is product
measurable and predictable in $v$ for each $u$. In particular,
\[
 \int_0^T\E\int_0^T\|G(u,v)\|_{\rm HS}^2\dd v\,\dd u
 =\int_0^{h\wedge T}\E\int_0^{T-s}\|\bar U_s(v)\|_{\rm HS}^2
      \dd v\,\dd s<\infty .
\]

Let $\mathcal I$ denote It\^o integration in $v$ over $[0,T]$
and $\mathcal C$ convolution by $\Lambda$ in the first time
variable, acting columnwise on matrices. For $D_B(u,v)=\ind_B(u)D(v)$
with $B$ Borel and $D$ predictable and square integrable,
\[
 (\mathcal C\mathcal I D_B)(t)
 =\left(\int_0^t\Lambda(t-u)\ind_B(u)\dd u\right)\mathcal I D
 =(\mathcal I\mathcal C D_B)(t).
\]
Finite sums of these functions are dense in the product $L^2$
space. By the integrated It\^o isometry, $\mathcal I$ extends
to an isometry into $L^2(\mathrm{d}u\,\dd\PP)$.
For our $G$ the resulting jointly measurable representative
agrees with $M_u$ almost surely for almost every $u$. Indeed,
along a subsequence both the approximants and their integrals
converge in the respective section $L^2$ norms for almost every
$u$, and the It\^o isometry identifies the limit.
On both product spaces Young's inequality bounds $\mathcal C$
by $\int_0^T\|\Lambda(w)\|\dd w$. Thus
$\mathcal C\mathcal I G=\mathcal I\mathcal C G$ by density.

For fixed $t$, $(\mathcal C G)(t,v)$ is predictable by product
measurability and vanishes for $v>t$. Substituting $s=u-v$ in
the convolution, we obtain in $L^2(\mathrm{d}t\,\dd\PP)$
\[
 (\Lambda*M)_t=\int_0^t
 \left(\int_0^{h\wedge(t-v)}\Lambda(t-v-s)\bar U_s(v)\dd s\right)
 \dd W^m_v .
\]
For $v<t$ the event $\{t\le\tau\}$ need not belong to
$\mathcal F_v$. We therefore enlarge the outer time interval
to $[0,T]$, retaining $\chi_v$ in $\bar U_s(v)$. The stopping
indicator now depends only on the integration time $v$ and the past.
By the It\^o isometry and Minkowski's inequality,
\begin{align*}
 \|\Lambda*M\|_{2,\tau}
 \le \|\Lambda*M\|_{2,T}
 & =\left(\E\int_0^T\int_0^t
 \|(\mathcal C G)(t,v)\|_{\rm HS}^2\dd v\,\dd t\right)^{1/2}\\
 &\le\int_0^{h\wedge T}\left(\E\int_0^{T-s}\int_0^{T-s-v}
 \|\Lambda(w)\bar U_s(v)\|_{\rm HS}^2\dd w\,\dd v\right)^{1/2}\dd s\\
 &\le b\int_0^{h\wedge T}\|U_s\|_{2,\tau,{\rm HS}}\dd s .
\end{align*}
The last inequality follows by applying the kernel bound
to each column of $\bar U_s(v)$.
\end{proof}

\subsection{Derivative estimates under the Dini condition}\label{sec:halfdini}

Suppose that $\gamma=1/2$ and that the bounded coefficient $f$
satisfies \eqref{eq:dinicond} on $H$. We prove the stopped
comparison for $T$ small in terms of the modulus alone. Put
\[
 \omega(r)=\sqrt r+\omega_{f,H}(r),\quad
 k(t)=\frac{\omega(\sqrt t)}{t},\qquad
 d(T)=\int_0^T k(t)\dd t=2\int_0^{\sqrt T}\frac{\omega(r)}r\dd r .
\]
Then $d(T)\to0$ as $T\downarrow0$, and by subdivision of a line
segment $\omega(R)/R\le2\omega(r)/r$ for $0<r\le R\le1$.

Let $F=F_m$ be the convolution of $\Pi_m f|_{E_m}$ with a
smooth probability density supported in $\overline B(0,1/m)$.
Then $\omega_F:=\omega_{F,E_m}\le\omega$. Write $P_t$ for the
transition semigroup with drift $-Ay+A^{1/2}F(y)$ and identity
diffusion. We claim that for $0<t\le T_0$,
with $T_0>0$ independent of $m$,
\begin{equation}\label{eq:halfsemigroup}
 \norm{D P_t F\,A^{1/2}}_\infty+
 \sup_{|h|=1}\norm{D D_h P_t F}_{\infty,\mathrm{HS}}
 \le C k(t).
\end{equation}
For fixed $h$ the Hilbert--Schmidt norm is taken in the remaining
derivative.
\begin{proof}[\textbf{Proof of \eqref{eq:halfsemigroup}}]
We first record two estimates for the time kernel.
For $0<t\le1/2$,
\begin{equation}\label{eq:halfkernels}
 (k*k)(t)\le 4 k(t)d(t),\qquad
 \int_0^t(t-u)^{-1/2}k(u)\dd u\le C t^{-1/2}d(2t).
\end{equation}
Indeed, split both integrals at $t/2$ and use $k(u)\le2k(t)$
on $[t/2,t]$. For the second integral also use
$tk(t)\log 2\le\int_t^{2t}k(u)\dd u$.

Although $F=F_m$ is smooth, the Dini condition does not
provide a bound on $\|DF_m\|_\infty$ uniform in $m$.
We therefore first establish the derivative estimates
for $R_{0,t}F$ by replacing $F$ in the drift with a
time-dependent approximation $b_s$ at scale $\sqrt{s}$.
We then recover the estimates for $P_tF$ by controlling
the contribution of $F-b_s$.

\par\smallskip
\noindent\textup{\textbf{Step~1.}}\enspace
We first estimate the derivatives of $R_{0,t}F$.
On each interval $2^{-j-1}<s\le2^{-j}$, $j\ge0$, choose $b_s$ constant
in time by applying \eqref{eq:net} at scale $2^{-(j+1)/2}$.
Then
\[
 \norm{F-b_s}_\infty\le C\omega(\sqrt{s}),\qquad
 \norm{Db_s}_\infty\le C\omega(\sqrt{s})/\sqrt{s}.
\]
For fixed $m$, $F$ is Lipschitz and $\omega(r)/r\to\infty$
as $r\downarrow0$. Thus we may take $b_s=F$ near zero,
retaining both bounds with only finitely many switches.
For $0\le a<u\le1$ the subdivision estimate implies
$\|Db_u\|_\infty\le C\omega(\sqrt{u-a})/\sqrt{u-a}$.
For $\ell=t-a$ and $0\le a<t\le T\le1/2$, it follows from
\eqref{eq:halfkernels} that
\[
 \sqrt\ell\int_a^t\frac{\|Db_u\|_\infty}{\sqrt{(t-u)(u-a)}}\dd u
 \le C\sqrt\ell\int_0^\ell(\ell-v)^{-1/2}k(v)\dd v
 \le C d(2T).
\]
Choose $T_0\le1/2$ so that \eqref{eq:jaccond} holds on $[0,T_0]$
independently of $m$ and the switching times.

For $0<t\le T_0$ and $|h|=1$, differentiate \eqref{eq:diffref}
with $a=0$. At fixed $m$ the flow bounds justify differentiation
under the integral. Applying \eqref{eq:bel} to the outer transition
operators and \eqref{eq:belw} to $R_{u,t}$, we obtain
\begin{align*}
 \norm{D D_h R_{0,t}G}_{\infty,\mathrm{HS}}
 &\le C\norm{DG}_\infty
 \left(t^{-1/2}+
 \int_0^t u^{-1/2}\norm{Db_u}_\infty(t-u)^{-1/2}\dd u\right)\\
 &\le C t^{-1/2}\norm{DG}_\infty .
\end{align*}
By $R_{0,t}=R_{0,t/2}R_{t/2,t}$ and \eqref{eq:bel},
\[
 \|D D_h R_{0,t}G\|_{\infty,{\rm HS}}
 \le Ct^{-1/2}\|D R_{t/2,t}G\|_\infty
 \le Ct^{-1}\|G\|_\infty .
\]
By \eqref{eq:belw} both bounds also hold for
$\|DR_{0,t}G\,A^{1/2}\|_\infty$. Keeping the reference drift
$(b_s)$ fixed, choose a single approximation $b$ of the test
function $F$ by \eqref{eq:net} at scale $\sqrt t$. We use $b$
only to split the test function. Applying the first bound to
$b$ and the second to $F-b$, we obtain
\begin{align*}
 &\|D R_{0,t}F\,A^{1/2}\|_\infty+
 \sup_{|h|=1}\|D D_h R_{0,t}F\|_{\infty,\mathrm{HS}}\le C t^{-1/2}\|Db\|_\infty+C t^{-1}\|F-b\|_\infty
 \le C k(t).
\end{align*}

\par\smallskip
\noindent\textup{\textbf{Step~2.}}\enspace
To transfer the derivative estimates from $R_{0,t}F$ to
$P_tF$, we apply It\^o's formula to $P_{t-s}F(Y_s)$ along
the reference diffusion starting at time zero.
By the backward equation,
\[
 P_tF=R_{0,t}F+
 \int_0^t R_{0,s}\big[(D P_{t-s}F\, A^{1/2})(F-b_s)\big]\dd s .
\]
Let $\Psi_m(t)$ denote the left-hand side of \eqref{eq:halfsemigroup}.
For $0<s<t$ put $G_s=(DP_{t-s}F\,A^{1/2})(F-b_s)$, so that
$\|G_s\|_\infty\le C\omega(\sqrt s)\Psi_m(t-s)$.
Differentiating at fixed $m$ and applying the two bounds of
order $s^{-1}$ from Step~1, we obtain
\begin{align*}
 \Psi_m(t)
 &\le C_0 k(t)+C\int_0^t s^{-1}\|G_s\|_\infty\dd s\\
 &\le C_0 k(t)+C_1(k*\Psi_m)(t).
\end{align*}
For $0<t\le T_0$ put $\mathcal J_m(t)=\sup_{0<u\le t}\Psi_m(u)/k(u)$.
This is finite at fixed $m$ by the flow bounds and $k(u)\ge u^{-3/4}$.
By \eqref{eq:halfkernels},
\[
 \mathcal J_m(t)\le C_0+C_1 \mathcal J_m(t)
 \sup_{0<u\le t}\frac{(k*k)(u)}{k(u)}
 \le C_0+4C_1 d(t)\mathcal J_m(t).
\]
Taking $T_0$ smaller if necessary so that $4C_1d(T_0)\le1/2$,
we obtain $\sup_m \mathcal J_m(T_0)\le2C_0$, which proves
\eqref{eq:halfsemigroup}.
\end{proof}

\subsection{Pathwise comparison under the Dini condition}\label{sec:dinicomparison}

We now apply \eqref{eq:halfsemigroup} to the two stopped projections.
Take $T\le T_0$ in \eqref{eq:stoppedproj} and write
$\|\cdot\|_2=\|\cdot\|_{2,\tau}$. Set
\[
 e^V_v=\Pi_m f(V_v)-F(\Pi_m V_v),\qquad
 \Delta_v G=G(\Pi_m X_v)-G(\Pi_m Y_v).
\]
For $V=X,Y$, $|e^V_v|\le\omega_{f,H}(|(I-\Pi_m)V_v|+1/m)$.
Hence $\|e^V\|_2\to0$ by bounded convergence.
For fixed $0<s\le T$, apply It\^o's formula to $P_{s-v}F$
along each stopped projection from $0$ to $s\wedge\tau$.
The backward equation cancels the generator term up to
$s\wedge\tau$. Restricting afterwards to $\{s\le\tau\}$ and
subtracting, we obtain
\begin{align*}
 \Delta_s F=B_s^X-B_s^Y+M_s,\qquad
 B_s^V=\int_0^s\chi_v(D P_{s-v}F)(\Pi_m V_v)\,A^{1/2}e^V_v\dd v,
 \end{align*}
where $
 M_s=\int_0^s\chi_v U_{s-v}(v)\dd W^m_v$ and $
 U_u(v)=\Delta_v(D P_u F).
$
At fixed $m$ the field $U$ is bounded up to $u=0$ and has the
product measurability verified in Section~\ref{sec:stopped}.
Using the representative of $M$ from Lemma~\ref{le:stopconv},
we obtain the first identity in the stopped norm by Fubini.
By \eqref{eq:halfsemigroup} and Young's inequality,
$\|B^V\|_2\le C d(T)\|e^V\|_2$.

Put $\Lambda(w)=A^{1/2}S_m(w)$. By variation of constants in
\eqref{eq:stoppedproj}, on the stopped interval we have
\[
 \Pi_m(X-Y)=\Lambda*(e^X-e^Y+B^X-B^Y+M).
\]
Since $\|\Lambda(w)\|\le Cw^{-1/2}$, Young's inequality yields
\[
 \|\Pi_m(X-Y)-\Lambda*M\|_2
 \le C\sqrt T\,(1+d(T))\sum_{V=X,Y}\|e^V\|_2
 \longrightarrow0 .
\]
For $z=\Pi_m(X_v-Y_v)$ and $0<u\le T$, symmetry of the Hessian and
\eqref{eq:halfsemigroup} imply
\[
 \|U_u(v)\|_{\rm HS}
 \le \int_0^1\big\|D D_z P_uF(\Pi_m Y_v+\lambda z)\big\|_{\rm HS}
               \dd\lambda
 \le C k(u)|z| .
\]
By the spectral identity at the start of Section~\ref{sec:ref},
Lemma~\ref{le:stopconv} applies with $b=2^{-1/2}$ and $h=T$. Hence
\begin{align*}
 \|\Pi_m(X-Y)\|_2
 &\le o_m(1)+2^{-1/2}\int_0^T\|U_u\|_{2,\tau,{\rm HS}}\dd u\le o_m(1)+C d(T)\|\Pi_m(X-Y)\|_2 .
\end{align*}
Only the first power of $k$ enters the integral. By
Section~\ref{sec:stopped}, $\|X-Y\|_2<\infty$. Since $C$ is
independent of $m$, monotone convergence as $m\to\infty$ yields
\[
 \|X-Y\|_2\le C d(T)\|X-Y\|_2 \qquad (0<T\le T_0).
\]
For $Cd(T)<1$ it follows that $\|X-Y\|_2=0$.
Continuity implies that almost surely on $\{\tau>0\}$ the two
paths agree throughout $[0,\tau]$.

\section{Pathwise uniqueness at the critical H\"older exponent}
\label{sec:criticalstrong}

Let $1/2<\gamma<1$ and $\beta=2\gamma-1$. The argument in
Section~\ref{sec:dinicomparison} used an integrable derivative bound
and a uniform estimate on the columns of the convolution kernel.
To see the difficulty at the critical exponent, consider a
bounded $\beta$-H\"older map $G:E_m\to E_m$ and a unit vector
$v$ with $Av=\lambda v$. Recall that $P_s^{0,m}$ denotes the
Ornstein--Uhlenbeck semigroup on $E_m$ with drift $-Ay$
(Section~\ref{sec:estimate}). For $s>0$ we have
\[
 \|(DP_s^{0,m}G)A^\gamma\|_\infty
 \le C_\gamma[G]_{\beta,E_m}s^{-1},\qquad
 \int_0^\infty |L^\gamma S(u)v|^2\dd u=\tfrac12\lambda^{2\gamma-1}.
\]
If $L$ is unbounded, the factor $s^{-1}$ in the first bound
cannot be replaced by $o(s^{-1})$ as $s\downarrow0$ uniformly in $m$.
Even the time integral of the gradient can be unbounded in $m$
for projections of a single H\"older map.
The second identity rules out a uniform column bound.

\subsection{The weighted gradient at the critical exponent}\label{app:weight}

The exponent in the first estimate also appears in
\citet[Proposition~3.2]{ABOS}. With noise parameter
$\delta=0$, derivative weight $\gamma$ and H\"older exponent
$\vartheta=\beta$, their exponent is
$(1-\beta)(1/2+\gamma)+\beta\gamma=1$.
Their bound involves the full H\"older norm of a scalar test.
We derive the estimate directly for vector-valued tests
using only the H\"older seminorm.

For a bounded $\beta$-H\"older map $G:E_m\to E_m$, $s>0$ and a
standard Gaussian vector $\xi$ in $E_m$,
\[
 P_s^{0,m}G(y)=\E G(S_m(s)y+C_s^{1/2}\xi),\qquad
 C_s=\int_0^s e^{-2uA}\dd u=(2A)^{-1}(I-e^{-2sA}).
\]
Fix $|h|=1$ and put $w=C_s^{-1/2}S_m(s)A^\gamma h$,
$u=w/|w|$. Write $\xi=Nu+\xi^\perp$, where $N=\ip{\xi}{u}$
is standard normal and independent of $\xi^\perp$. Set
$Y=S_m(s)y+C_s^{1/2}\xi^\perp$. Translating $y$ by $tA^\gamma h$
translates $N$ by $t|w|$. Differentiating the one-dimensional
Gaussian density at $t=0$ and using $\E[N G(Y)]=0$, we obtain
\[
 (DP_s^{0,m}G)(y)A^\gamma h
 =|w|\,\E\big[N\{G(Y+NC_s^{1/2}u)-G(Y)\}\big].
\]
The Gaussian density has integrable first derivatives, so its
translates are differentiable in $L^1$. This justifies differentiation
for bounded $G$.
Since $\|C_s\|\le s$ and
\[
 |w|^2\le\sup_{\lambda>0}
 \frac{2\lambda^{2\gamma+1}}{e^{2\lambda s}-1}
 \le C_\gamma s^{-2\gamma-1},
\]
we obtain from the H\"older bound on the increment
\[
 \|(DP_s^{0,m}G)A^\gamma\|_\infty
 \le C_\gamma [G]_{\beta,E_m}\E|N|^{1+\beta}
        s^{-\gamma-1/2+\beta/2}
 \le C_\gamma [G]_{\beta,E_m}s^{-1}.
\]

At the half power, \citet[Theorem~6 and Corollary~7]{DP}
proved that for $\lambda_k\sim k^2$ with strictly increasing
eigenvalues the weighted resolvent gradient at zero is unbounded
over $C_b^2$ tests of supremum norm at most one. Here we fix a
single $\beta$-H\"older input and allow any unbounded $L$.
Its projections will attain the order $s^{-1}$ at arbitrarily
small times. Choose a subsequence $(e_{k_j})$ of the ordered basis
with $\mu_j=\lambda_{k_j}$, $\mu_1\ge1$ and $\mu_{j+1}\ge4\mu_j$.
Put
\[
 \Phi(y)=\sum_{j\ge1}\mu_j^{-\beta/2}
    \sin(\sqrt{\mu_j}\,\ip{y}{e_{k_j}})e_1,\qquad
 \Phi_m=\Pi_m\Phi|_{E_m}.
\]
The series converges absolutely and uniformly. For $d=|y-z|>0$,
comparison with two geometric series yields
\[
 |\Phi(y)-\Phi(z)|
 \le d\sum_{\mu_j\le d^{-2}}\mu_j^{(1-\beta)/2}
    +2\sum_{\mu_j>d^{-2}}\mu_j^{-\beta/2}
 \le C_\beta d^\beta .
\]
Only terms with $k_j\le m$ survive on $E_m$. Thus the smooth maps $\Phi_m$ have uniformly bounded supremum
norms and $\beta$-H\"older seminorms. Write
$B_m(s)=(DP_s^{0,m}\Phi_m)(0)A^\gamma$. For $k_j\le m$ the
variance in direction $e_{k_j}$ is $(1-e^{-2\mu_js})/(2\mu_j)$.
The Gaussian characteristic function and
$\gamma+(1-\beta)/2=1$ yield
\[
 B_m(s)e_{k_j}=\mu_j e^{-\mu_js-(1-e^{-2\mu_js})/4}e_1 .
\]
Hence $\|B_m(s)\|\ge e^{-9/4}s^{-1}$ when $k_j\le m$ and $1\le\mu_js\le2$.
For the Dirichlet Laplacian on $(0,\pi)$ take $k_j=2^j$.
For each $0<s\le1/4$, choose $j$ with $1\le4^js\le4$.
Then $\sup_m\|B_m(s)\|\ge e^{-17/4}s^{-1}$.

To see why time integration need not restore a uniform bound,
fix $T>0$ and return to an arbitrary unbounded spectrum.
Since the range of $\int_0^T B_m(s)\dd s$ lies in $\R e_1$,
its operator norm equals its Hilbert--Schmidt norm. Thus
\[
 \begin{aligned}
 \left\|\int_0^T B_m(s)\dd s\right\|^2
 &=\sum_{k_j\le m}\left(\int_0^{\mu_j T}
       e^{-u-(1-e^{-2u})/4}\dd u\right)^2\\
 &\ge e^{-9/2}\#\{j:k_j\le m,\ \mu_jT\ge2\}.
 \end{aligned}
\]
The lower bound follows by integrating over $[1,2]$ whenever
$\mu_jT\ge2$. It tends to infinity for every fixed $T>0$,
although each $\Phi_m$ is smooth.

In the proof of Proposition~\ref{pr:strongcrit} we estimate the
weighted derivative of the reference semigroup on Lipschitz tests. By \eqref{eq:belw} the
time singularity is then $s^{-\gamma}$. We estimate the H\"older
drift error after time averaging. At scale $l=\sqrt s$,
\eqref{eq:averageholder} contributes the factor $s^{(\eta-1)/2}$,
where $\eta>\beta$ by \eqref{eq:bandexponents}. Thus the power
$s^{-\gamma+(\eta-1)/2}=s^{-1+(\eta-\beta)/2}$ in Step~4
is integrable at zero.

\subsection{Spectral bands and time averages}\label{sec:bands}

On a spectral band $L\sim a^{-2}$, the semigroup decays on
the time scale $a^2$. We use this scale to relate the component
of $X-Y$ on the band to time averages of $g(X)-g(Y)$ for
Lipschitz tests $g$. We first assume that the critical
H\"older seminorm of $f$ is small on all of $H$.

\begin{proposition}\label{pr:strongcrit}
Assume \ref{hyp:L}. Let $1/2<\gamma<1$ and $\beta=2\gamma-1$. There exists
$\varepsilon_\gamma>0$, depending only on $\gamma$, such that
pathwise uniqueness holds for every bounded $f:H\to H$ with
$[f]_{\beta,H}\le\varepsilon_\gamma$. More precisely, under the
assumptions of Section~\ref{sec:stopped} with this $f$ and $T\le1$,
almost surely $X_t=Y_t$ for all $t\in[0,\tau]$ on $\{\tau>0\}$.
\end{proposition}

\begin{proof}
Put $M=[f]_{\beta,H}$, $Z=X-Y$ and $\Delta g(t)=g(X_t)-g(Y_t)$.
We omit $\tau$ from the stopped norms $\|\cdot\|_2$ and
$\|\cdot\|_{2,{\rm HS}}$ and extend processes by zero to negative
times. Fix exponents depending only on $\gamma$ such that
\begin{equation}\label{eq:bandexponents}
 0<\delta<1-\eta<\theta<\min(\beta,1-\beta),
 \qquad \delta<\sigma<1 .
\end{equation}
This is possible since $0<\beta<1$. In particular,
$\max(\beta,1-\beta)<\eta<1-\delta$.

For $a=2^{-n}$, $n\ge1$, let $P_a$ be the spectral projection
of $L$ on $[a^{-2},4a^{-2})$. Include $P_1$ for the eigenvalues
below $4$ in all sums and suprema over $a$. Set
\[
 \mathcal D=\sup_a a^\delta\|P_aZ\|_2,\qquad
 (K_\rho V)(t)=\rho^{-2}\int_0^t e^{-(t-u)/\rho^2}V(u)\dd u .
\]
At scale $0<r\le1$ we use deterministic bounded tests $g:H\to H$
with $\operatorname{Lip}(g)\le r^{-1}$. We require
$\|g\|_\infty\le1$ only for $r<1$. Let $\mathcal B$ be the least
constant such that for all these tests and all $0<r,\rho\le1$,
\begin{equation}\label{eq:averagedtest}
 \|K_\rho\Delta g\|_2\le\mathcal B N(r,\rho),\qquad
 N(r,\rho)=\rho^{-\delta}r^{-1}\min\{1,(r/\rho)^\eta\}.
\end{equation}
Both quantities are finite. Indeed, $\mathcal D\le\|Z\|_2$
by Section~\ref{sec:stopped}. Since $T\le1$, $N(r,\rho)\ge1$
and $K_\rho$ is a contraction, the bounds $|\Delta g|\le2$
for $r<1$ and $|\Delta g|\le|Z|$ for $r=1$ imply
$\mathcal B\le\max(2,\|Z\|_2)$.
We now show in four steps that $\mathcal B$ and $\mathcal D$
vanish for sufficiently small $M$.

\smallskip
\noindent\textup{\textbf{Step~1.}}\enspace
We first estimate $\mathcal D$ in terms of $\mathcal B$.
For a bounded $\alpha$-H\"older map $q:H\to H$, $0<\alpha<1$,
take the Lipschitz approximants $q_v$ constructed before
mollification in the proof of \eqref{eq:net}. With seminorms
taken on the whole space, these satisfy
\[
 \|q_v\|_\infty\le\|q\|_\infty,\qquad
 \|q_v-q\|_\infty+v\operatorname{Lip}(q_v)\le C v^\alpha[q]_\alpha .
\]
For $0<l\le1$ set $v_j=2^{-j}l$, $j\ge0$. The series
$
 q=q_l+\sum_{j\ge0}(q_{v_{j+1}}-q_{v_j})
$
converges uniformly, with
$\|q_{v/2}-q_v\|_\infty+v\operatorname{Lip}(q_{v/2}-q_v)
\le Cv^\alpha[q]_\alpha$ for $v=v_j$.

Take $\alpha=\theta$ and $0<l\le\rho$. Put
$U=\|q\|_\infty+l^\theta[q]_\theta$. The first term is a test
at scale $l$ after division by $CU$ and the differences are tests
at scale $v$ after division by $CU(v/l)^\theta$, omitting zero
terms. By \eqref{eq:averagedtest},
\begin{align*}
 \|K_\rho\Delta q\|_2
 &\le C\mathcal B U\left(N(l,\rho)+
       \sum_{j\ge0}2^{-j\theta}N(2^{-j}l,\rho)\right)\le C\mathcal B U\rho^{-\delta-\eta}l^{\eta-1}
       \sum_{j\ge0}2^{-j(\theta+\eta-1)} .
\end{align*}
Since $\theta+\eta>1$ by \eqref{eq:bandexponents}, we obtain
\begin{equation}\label{eq:averageholder}
 \|K_\rho\Delta q\|_2\le C\mathcal B\,\rho^{-\delta-\eta}
          l^{\eta-1}\big(\|q\|_\infty+l^\theta[q]_\theta\big).
\end{equation}
For $q=f$ take $\alpha=\beta$, $l=1$ and denote the approximants
by $f^{[r]}$. If $M=0$ the drift difference vanishes and the
conclusion follows from \eqref{eq:stoppedproj}. Otherwise
$f^{[1]}/(2M)$ is a test at scale one since
$\operatorname{Lip}(f^{[1]})\le2M$ and no common supremum bound
is required there. Applying \eqref{eq:averagedtest} as above yields
\begin{equation}\label{eq:averagef}
 \|K_\rho\Delta f\|_2
 \le CM\mathcal B\rho^{-\delta}
  \sum_{r=1,1/2,\ldots}r^{\beta-1}\min\{1,(r/\rho)^\eta\}
 \le CM\mathcal B\rho^{\beta-1-\delta} .
\end{equation}
The powers of $r$ in the two sums over $r\ge\rho$ and $r<\rho$
are $\beta-1<0$ and $\beta-1+\eta>0$, respectively.

On a nonempty band set $A_a=L|_{P_aH}$ and
$v_a=P_a K_a\Delta f$. Before stopping we have $v_a(0)=0$ and
$a^2v_a'+v_a=P_a\Delta f$. For $0<t\le\tau$, variation of
constants in \eqref{eq:stoppedproj} and integration by parts
on the finite-dimensional space $P_aH$ yield
\[
 \begin{aligned}
 P_aZ_t
 &=A_a^\gamma\int_0^t e^{-(t-u)A_a}(a^2v_a'(u)+v_a(u))\dd u\\
 &=A_a^\gamma\left(a^2v_a(t)+
       \int_0^t e^{-(t-u)A_a}(I-a^2A_a)v_a(u)\dd u\right).
 \end{aligned}
\]
We have $\|A_a^\gamma\|\le4^\gamma a^{-2\gamma}$,
$\|I-a^2A_a\|\le3$ and $\int_0^T\|e^{-uA_a}\|\dd u\le a^2$,
using $e^{-u/a^2}$ for $a<1$ and $T\le1$ for $a=1$.
Young's inequality in the stopped norm and \eqref{eq:averagef}
therefore imply
\[
 a^\delta\|P_aZ\|_2
 \le C a^{\delta+2-2\gamma}\|K_a\Delta f\|_2
 \le CM\mathcal B\,a^{1-2\gamma+\beta}=CM\mathcal B .
\]
Taking the supremum over $a$, we obtain
\begin{equation}\label{eq:DfromB}
 \mathcal D\le CM\mathcal B .
\end{equation}

\noindent\textup{\textbf{Step~2.}}\enspace
To estimate $\mathcal B$, we smooth a test at scale $r$ by a
reference diffusion. Fix $g,r,\rho$ as in \eqref{eq:averagedtest}
and, for $K>1$ to be chosen later, put
$
 R=\min(Kr,\rho)$ and $ h=R^2.
$
In the notation of Section~\ref{sec:ref}, take $F=\Pi_m f|_{E_m}$
and choose $b$ by \eqref{eq:net} at scale $R$. Then
\begin{equation}\label{eq:approxcrit}
 \|F-b\|_\infty\le CM R^\beta,\quad
 \|Db\|_\infty\le CM R^{\beta-1},\quad
 [F-b]_\theta\le CM R^{\beta-\theta}.
\end{equation}
For the last bound use $M d^\beta+CM R^{\beta-1}d$ for the
increment at distance $d\le R$ and $2\|F-b\|_\infty$ for $d>R$.
Since $b$ is independent of time, the left side of
\eqref{eq:jaccond} on $[0,h]$ is bounded by
\[
 \sup_{0<\ell\le h}\ell^\gamma\|Db\|_\infty
 \int_0^\ell(\ell-u)^{-\gamma}u^{-\gamma}\dd u
 \le C_\gamma M R^{\beta-1}h^{1-\gamma}=C_\gamma M .
\]
Thus \eqref{eq:jaccond} holds for $M\le M_0(\gamma)\le1$ with
$M_0(\gamma)>0$ independent of $K$. Assume this bound henceforth.
Write $Q_s=R_{0,s}$ for the resulting semigroup on $0\le s\le h$,
even if $h>T$.

Mollify $\Pi_m g|_{E_m}$ at radius $1/m$ as in
Section~\ref{sec:halfdini}. The resulting $g_m$ satisfies the
same test bounds. Put $H_s=(DQ_sg_m)A^\gamma$ for $0\le s\le h$.
We claim that in operator norm
\begin{equation}\label{eq:criticalH}
 \|H_s\|_\infty+s^{\theta/2}[H_s]_\theta
       \le C r^{-1}s^{-\gamma},\qquad 0<s\le h .
\end{equation}
For the supremum bound use $\|Dg_m\|_\infty\le r^{-1}$ in
\eqref{eq:belw}. For a smooth
bounded matrix field $V$ with bounded derivatives apply
\eqref{eq:bel} to $\ip{Vw}{z}$ and take the supremum over unit
$w,z$. By contractivity,
\[
 \|Q_u V(y)-Q_u V(y')\|
 \le C\|V\|_\infty\min\{1,u^{-1/2}|y-y'|\}
 \le C\|V\|_\infty u^{-\theta/2}|y-y'|^\theta .
\]
By \eqref{eq:diffref} and time homogeneity,
\begin{equation}\label{eq:Qflow}
 DQ_sg_m=(Q_sDg_m)S_m(s)+
       \int_0^s Q_u[H_{s-u}Db]S_m(u)\dd u .
\end{equation}
Multiply on the right by $A^\gamma$ and use the preceding bound
for each outer semigroup. Since $\theta<1-\beta=2-2\gamma$,
\begin{align*}
 [H_s]_\theta
 &\le Cr^{-1}s^{-\gamma-\theta/2}
  +CM R^{\beta-1}r^{-1}\int_0^s u^{-\gamma-\theta/2}(s-u)^{-\gamma}\dd u\\
 &\le Cr^{-1}s^{-\gamma-\theta/2}
       \big(1+M R^{\beta-1}s^{1-\gamma}\big).
\end{align*}
This proves \eqref{eq:criticalH} since
$R^{\beta-1}s^{1-\gamma}\le1$ for $s\le R^2$.

For a unit vector $w\in\Pi_m P_aH$, set
$p_a(u)=\min\{1,(a/\sqrt u)^\sigma\}$. We next prove that
\begin{equation}\label{eq:dirband}
 \|D_wQ_sg_m\|_\infty+
 \sqrt s\,\sup_y\|D D_wQ_sg_m(y)\|_{\rm HS}
 \le C r^{-1}p_a(s),\qquad 0<s\le h .
\end{equation}
Indeed $|S_m(u)w|\le C p_a(u)$ for $0<u\le1$ by spectral
decay for $a<1$ and contractivity for $a=1$. Apply
\eqref{eq:Qflow} to $w$. For $j=0$ use contractivity and for
$j=1$ differentiate the outer semigroup and use \eqref{eq:bel}
with the vector test $H_{s-u}Db\,S_m(u)w$ in the integral.
Differentiation is justified by the smooth flow bounds at fixed
$m$. Since $p_a(u)\le(s/u)^{\sigma/2}p_a(s)$ for $u\le s$, the
integral terms are bounded by
\begin{align*}
 CM R^{\beta-1}r^{-1}
 \int_0^s u^{-j/2}(s-u)^{-\gamma}p_a(u)\dd u
 &\le CM R^{\beta-1}r^{-1}s^{\sigma/2}p_a(s)
 \int_0^s u^{-(j+\sigma)/2}(s-u)^{-\gamma}\dd u\\
 &\le CM r^{-1}s^{-j/2}p_a(s).
\end{align*}
Here $(j+\sigma)/2<1$ and $R^{\beta-1}s^{1-\gamma}\le1$.
The same two estimates for the test $(Dg_m)S_m(s)w$ bound
the first term in \eqref{eq:Qflow} by $Cr^{-1}s^{-j/2}p_a(s)$,
proving \eqref{eq:dirband}.

Write $\Delta_m V(t)=V(\Pi_m X_t)-V(\Pi_m Y_t)$ for tests on
$E_m$. Set $z_a=\Pi_m P_a Z_t$ and $y_\lambda=\Pi_m(Y_t+\lambda Z_t)$.
By symmetry of the Hessian,
\[
 \Delta_m(DQ_sg_m)(t)
 =\sum_a\int_0^1 D D_{z_a} Q_sg_m(y_\lambda)\dd\lambda .
\]
For each $z_a\ne0$ only the direction $z_a/|z_a|$ occurs in
\eqref{eq:dirband}, irrespective of the rank of $P_a$. Applying
the mean value formula also to $Q_sg_m$ and using Minkowski's
inequality, we obtain
\begin{align}
 &\|\Delta_m(Q_sg_m)\|_2+
 \sqrt{s}\,\|\Delta_m(DQ_sg_m)\|_{2,{\rm HS}}\notag\\
 &\le Cr^{-1}\sum_a p_a(s)\|P_aZ\|_2\notag\\
 &\le C\mathcal D r^{-1}
 \left(\sum_{a\ge\sqrt s}a^{-\delta}
  +s^{-\sigma/2}\sum_{a<\sqrt s}a^{\sigma-\delta}\right)
 \le C\mathcal D r^{-1}s^{-\delta/2} .\label{eq:pairtest}
\end{align}
The last estimate follows by summing the geometric series since $0<\delta<\sigma$.

\noindent\textup{\textbf{Step~3.}}\enspace
We now apply the backward equation for $Q$ on a time interval
of length at most $h$. Write $\mathsf T_s V(t)=\ind_{\{t\ge s\}}V(t-s)$ and set
\[
 q_s=H_s(F-b),\qquad U_s(v)=\Delta_m(DQ_sg_m)(v),
 \qquad 0\le s\le h .
\]
Fix $0<t\le T$ and put $u_0=(t-h)^+$,
$\zeta=u_0\vee(t\wedge\tau)$. For $V=X,Y$ write
$x_v=\Pi_m V_v$, $\xi_v=x_{v\wedge\tau}$ and
$d_v=\Pi_m f(V_v)-b(x_v)$. Apply It\^o's formula to
$Q_{t-v}g_m(\xi_v)$ from $u_0$ to $\zeta$. For $u_0<v\le t$
we have $\ind_{\{v\le\zeta\}}=\chi_v=\ind_{\{v\le\tau\}}$.
Thus the time derivative and the generator cancel by the
backward equation on the same interval, empty when $\tau\le u_0$.
By \eqref{eq:stoppedproj},
\begin{align*}
 Q_{t-\zeta}g_m(\xi_\zeta)-Q_{t-u_0}g_m(\xi_{u_0})
 &=\int_{u_0}^t\chi_v H_{t-v}(x_v)d_v\dd v+\int_{u_0}^t\chi_v(DQ_{t-v}g_m)(x_v)\dd W^m_v .
\end{align*}
Restrict to $\{t\le\tau\}$ and subtract. For $t<h$ the initial
terms cancel since $X_0=Y_0$ there. For $t\ge h$ their difference
is $\Delta_m(Q_hg_m)(t-h)$. Split
$d_v=(F-b)(x_v)+\Pi_m(f(V_v)-f(x_v))$ and substitute $s=t-v$
in the drift. In the stopped norm this yields
\begin{align}
 \Delta_m g_m(t)
 &=\mathsf T_h\big(\Delta_m(Q_hg_m)\big)(t)
  +\int_0^h \mathsf T_s(\Delta_m q_s)(t)\dd s
  +\mathcal M^m_t+e_m(t),\notag\\
 \mathcal M^m_t
 &=\int_{(t-h)^+}^t \chi_v U_{t-v}(v)\dd W^m_v .
 \label{eq:stochlag}
\end{align}
Here $\mathcal M^m$ is defined on all of $[0,T]$. The field $U$
has the product measurability of Section~\ref{sec:stopped} and
$\|U_s(v)\|_{\rm HS}\le 2C\sqrt m/r$ by \eqref{eq:jac} for
$s>0$ and by $\|Dg_m\|_\infty\le r^{-1}$ for $s=0$. Hence the measurable representative in
Lemma~\ref{le:stopconv} and Fubini's theorem justify
\eqref{eq:stochlag}. The error $e_m(t)$ is the difference for
$V=X,Y$ of the integrals
\[
 \int_{(t-h)^+}^{t}H_{t-v}(\Pi_m V_v)
        \Pi_m\big(f(V_v)-f(\Pi_m V_v)\big)\dd v .
\]
For fixed $r,\rho,K$, \eqref{eq:criticalH}, Young's inequality
and bounded convergence imply
\[
 \|e_m\|_2\le Cr^{-1}\int_0^h s^{-\gamma}\dd s
       \sum_{V=X,Y}\|f(V)-f(\Pi_mV)\|_2\longrightarrow0 .
\]
Also $g_m(\Pi_m y)\to g(y)$ for every $y\in H$ and
$|\Delta_m g_m|\le r^{-1}|Z|$, so $\Delta_m g_m\to\Delta g$
in the stopped norm.

\noindent\textup{\textbf{Step~4.}}\enspace
To close the estimate for $\mathcal B$, we apply $K_\rho$ to
\eqref{eq:stochlag}. This is legitimate since
$\chi K_\rho V=\chi K_\rho(\chi V)$ pathwise. Zero extension and
$\chi_t\le\chi_{t-s}$ for $t\ge s$ imply
\[
 \|K_\rho\mathsf T_s V\|_2
 =\|\mathsf T_s K_\rho V\|_2
 \le \|K_\rho V\|_2 \le \|V\|_2 .
\]
Write $N=N(r,\rho)$. If $Kr<\rho$, then $r<1$ and $R=Kr$.
By contractivity and \eqref{eq:bel}, $Q_hg_m$ has supremum norm
at most one and Lipschitz constant at most $C/R$. Hence
$(Q_hg_m)\circ\Pi_m$ divided by a fixed constant is a test
at scale $R$. If $Kr\ge\rho$, use \eqref{eq:pairtest} at
$h=\rho^2$. We obtain
\[
 \|K_\rho\mathsf T_h(\Delta_m(Q_hg_m))\|_2
 \le
 \begin{cases}
 C\mathcal B N(R,\rho)=C K^{\eta-1}\mathcal B N,& Kr<\rho,\\
 C\mathcal D r^{-1}\rho^{-\delta}\le C K^\eta\mathcal D N,& Kr\ge\rho .
 \end{cases}
\]

Since $\sqrt s\le R$, \eqref{eq:approxcrit} and
\eqref{eq:criticalH} imply
\begin{align*}
 \|q_s\|_\infty+s^{\theta/2}[q_s]_\theta
 &\le \big(\|H_s\|_\infty+s^{\theta/2}[H_s]_\theta\big)
       \big(\|F-b\|_\infty+s^{\theta/2}[F-b]_\theta\big)\le C M R^\beta r^{-1}s^{-\gamma}.
\end{align*}
For each $0<s\le h$ the test $q_s\circ\Pi_m$ is deterministic.
By Minkowski's inequality, the contraction property of
$\mathsf T_s$ and \eqref{eq:averageholder} with
$l=\sqrt s\le R\le\rho$,
\begin{align*}
 \left\|K_\rho\int_0^h\mathsf T_s(\Delta_m q_s)\dd s\right\|_2
 &\le\int_0^h\|K_\rho\Delta_m q_s\|_2\dd s\\
 &\le CM\mathcal B\rho^{-\delta-\eta}R^\beta r^{-1}
       \int_0^{R^2}s^{-1+(\eta-\beta)/2}\dd s\\
 &\le CM\mathcal B\rho^{-\delta}r^{-1}(R/\rho)^\eta
 \le CM\mathcal B K^\eta N .
\end{align*}
Here $\eta>\beta$ by \eqref{eq:bandexponents} and
$R/\rho\le K\min\{1,r/\rho\}$.

For $\mathcal M^m$ use Lemma~\ref{le:stopconv} with
$\Lambda(w)=\rho^{-2}e^{-w/\rho^2}I$. Since
\[
 \int_0^T|\Lambda(w)z|^2\dd w
   =\frac{1-e^{-2T/\rho^2}}{2\rho^2}|z|^2 ,
\]
we can use \eqref{eq:pairtest} after interchanging the integrals
to obtain, uniformly in $m$,
\begin{align*}
 \|K_\rho\mathcal M^m\|_2
 &\le \frac{1}{\sqrt2\,\rho}\int_0^{h\wedge T}
                          \|U_s\|_{2,{\rm HS}}\dd s\\
 &\le C\mathcal D r^{-1}\rho^{-1}
             \int_0^{R^2}s^{-(1+\delta)/2}\dd s\\
 &\le C\mathcal D r^{-1}\rho^{-\delta}(R/\rho)^{1-\delta}
 \le C K^\eta\mathcal D N,
\end{align*}
where the integral equals $2R^{1-\delta}/(1-\delta)$ and
$(R/\rho)^{1-\delta}\le(R/\rho)^\eta$ by \eqref{eq:bandexponents}.
Squaring the derivative bound before integrating in $s$ would
instead lead to the nonintegrable kernel $s^{-1-\delta}$.

For fixed $g,r,\rho,K$, Step~3 implies
$K_\rho\Delta_m g_m\to K_\rho\Delta g$ and $K_\rho e_m\to0$
in the stopped norm. Combining the three uniform bounds, we obtain
\[
 \frac{\|K_\rho\Delta g\|_2}{N}
 \le (CK^{\eta-1}+CMK^\eta)\mathcal B+CK^\eta\mathcal D .
\]
Only now do we take the supremum over tests and scales.
By \eqref{eq:DfromB}, we have
\[
 \mathcal B\le (C K^{\eta-1}+C' M K^\eta)\mathcal B .
\]
Both constants depend only on $\gamma$. First choose $K>1$
so that $CK^{\eta-1}\le1/4$, then
$0<\varepsilon_\gamma\le M_0(\gamma)$ so that
$C'\varepsilon_\gamma K^\eta\le1/4$. For $M\le\varepsilon_\gamma$
the finiteness of $\mathcal B$ implies $\mathcal B=0$, hence
$\mathcal D=0$. By countability of the bands and continuity,
all $P_a Z$ vanish throughout $[0,\tau]$ almost surely on
$\{\tau>0\}$. Their orthogonal sum is $Z$. For solutions on a
longer interval we repeat the comparison at deterministic times,
as the common initial state may be random.
\end{proof}

\subsection{Localization}\label{sec:localstrong}

Let $X,Y$ be two solutions from $x$ driven by the same noise on
$[0,T]$. We prove pathwise uniqueness under the local assumptions
of Theorem~\ref{th:main}(ii), without a growth bound.
For $\gamma<1/2$, put $g=L^{\gamma-1/2}f$. Then
\[
 L^{1/2}S(t)g(y)=L^\gamma S(t)f(y),\qquad
 \omega_{g,U}(r)\le\|L^{\gamma-1/2}\|\,\omega_{f,U}(r).
\]
Thus we may assume $1/2\le\gamma<1$.

By continuity of $f$ and separability of $H$, we can cover $H$
by the interiors of countably many closed balls $B_j$ on each
of which $f$ is bounded and satisfies \eqref{eq:dinicond} or
\eqref{eq:smallcond}, as appropriate.
Let $\pi_j$ be the metric projection onto $B_j$ and put
$\widetilde f_j=f\circ\pi_j$. Since $\pi_j$ is nonexpansive,
\[
 \begin{cases}
 \displaystyle
 \int_0^1\omega_{\widetilde f_j,H}(r)\,\frac{\dd r}{r}
 \le\int_0^1\omega_{f,B_j}(r)\,\frac{\dd r}{r}<\infty,
 &\gamma=1/2,\\[6pt]
 [\widetilde f_j]_{2\gamma-1,H}
 \le [f]_{2\gamma-1,B_j}\le\varepsilon_\gamma,
 &1/2<\gamma<1 .
 \end{cases}
\]
For $\gamma=1/2$ let $T_j>0$ be the comparison time for
$\widetilde f_j$ in Section~\ref{sec:dinicomparison}. For $\gamma>1/2$
take $T_j=1$ by Proposition~\ref{pr:strongcrit}.
Fix $j$ and deterministic $0\le u<v\le T$ with $h=v-u\le T_j$.
For $E=\{X_u=Y_u\in B_j^\circ\}$ set
\[
 \tau=\ind_E\left(h\wedge\inf\{s\in[0,h]:
 (X_{u+s},Y_{u+s})\notin B_j^\circ\times B_j^\circ\}\right).
\]
Since $E\in\mathcal F_u$, $\tau$ is a stopping time for the
shifted filtration. Since $\widetilde f_j=f$ on $B_j$, subtracting the
coordinate identities $M_k^f(V)=W_k$, $V=X,Y$, at times
$u$ and $u+(s\wedge\tau)$ in \eqref{eq:residual} shows that
the shifted processes satisfy
\eqref{eq:stoppedproj} with coefficient $\widetilde f_j$ and
noise $W_{u+\cdot}-W_u$. The stopped comparison yields
\[
 \ind_E\sup_{0\le s\le\tau}|X_{u+s}-Y_{u+s}|=0
 \qquad\text{almost surely}.
\]

By countability this identity holds on one event of probability
one for every $j$ and all such rational $u,v$. Fix an outcome in
this event for which $X,Y$ are continuous and $X_0=Y_0$, and put
\[
 r=\max\{t\in[0,T]:X_s=Y_s\ \text{for all }s\in[0,t]\}.
\]
If $r<T$, choose $j$ with $X_r=Y_r\in B_j^\circ$.
By continuity there are rational $0\le u\le r<v\le T$ such that
\[
 v-u\le T_j,\qquad X([u,v])\cup Y([u,v])\subseteq B_j^\circ .
\]
Then $E$ holds and $\tau=v-u$, so the paths agree up to $v$,
contrary to the definition of $r$. Thus $r=T$.

\subsection{Strong solutions and convergence of the Galerkin scheme}
\label{sec:coupling}

We first show that the conditional law of a solution given the
noise is a point mass. To apply pathwise uniqueness, we must
check that the noise remains Brownian when the two solutions
are coupled.

\begin{proof}[Completion of the proof of Theorem~\ref{th:main}(ii)]
Consider two weak solutions from $x$ on a common interval
$I=[0,T]$ or $[0,\infty)$. Write $\mathcal W$ for the product
of the coordinate noise path spaces on $I$ and $\nu$ for product
Wiener measure. On $C(I,H)\times\mathcal W$ disintegrate the
joint laws of the state and the noise as
\[
 P_i(\dd z,\dd w)=K_i(w,\dd z)\nu(\dd w),\qquad
 K_i p(w)=\int p(z)K_i(w,\dd z),\quad i=1,2 .
\]
Here $w$ represents the coordinate path $\Xi$ of
Section~\ref{sec:canonical}. Put $w^t=w(\cdot\wedge t)$.
For any bounded Borel function $p$ of the state through $t$,
\begin{equation}\label{eq:pastkernel}
 K_i p(w)=\E_{P_i}[p(z)\mid w]
         =\E_{P_i}[p(z)\mid w^t]\qquad P_i\text{-a.s.}
\end{equation}
Indeed, the noise increments after $t$ are independent of the
joint past. Testing against products of functions of $w^t$
and of these increments proves the second equality.

Couple the two laws by setting
\[
 Q(\dd z_1,\dd z_2,\dd w)
 =K_1(w,\dd z_1)K_2(w,\dd z_2)\nu(\dd w).
\]
Let $p_1,p_2$ be as in \eqref{eq:pastkernel}, let $a$ be a
bounded Borel function of $w^t$ and let $b$ be a bounded Borel
function of the increments after $t$. By \eqref{eq:pastkernel},
\begin{align*}
 \E_Q[p_1(z_1)p_2(z_2)a(w^t)b(w)]
 &=\int (K_1p_1)(w)(K_2p_2)(w)a(w^t)b(w)\nu(\dd w)\\
 &=\E_Q[p_1(z_1)p_2(z_2)a(w^t)]\,\E_\nu b .
\end{align*}
A monotone class argument proves independence of the future
increments from the joint past. Moreover, by the two marginals,
\[
 z_1(0)=z_2(0)=x,\qquad M_j^f(z_1)=w_j=M_j^f(z_2)
 \quad\text{for all }j,\quad Q\text{-a.s.}
\]
By Section~\ref{sec:canonical}, both states solve the equation
with the same noise in the joint filtration. Pathwise uniqueness
from Section~\ref{sec:localstrong} implies $Q(z_1=z_2)=1$. This proves uniqueness
in law without a growth bound.

Taking $P_1=P_2=P$ and $K_1=K_2=K$, we obtain for
$\nu$-almost every $w$,
\[
 1=K(w,\cdot)^{\otimes 2}\{(z_1,z_2):z_1=z_2\}
   =\int K(w,\{z\})K(w,\dd z).
\]
Thus $K(w,\cdot)=\delta_{\Phi(w)}$. The Dirac embedding is
continuous and injective on the Polish path space, so the
Lusin--Souslin theorem allows us to choose $\Phi$ Borel.

Now assume linear growth and take $P$ to be the joint law of
a global weak solution from Proposition~\ref{pr:exist} and its noise.
The moment estimate in its proof yields
$\E_P|z(q)|^2<\infty$ for every dyadic $q>0$.
By truncation in \eqref{eq:pastkernel} and the Doob--Dynkin
lemma, there are Borel maps $\phi_q:\mathcal W\to H$ such that
\[
 \Phi(w)_q=\E_P[z(q)\mid w]
          =\E_P[z(q)\mid w^q]=\phi_q(w^q)
 \qquad P\text{-a.s.}
\]
Set $\phi_0\equiv x$. On the prescribed noise space use the
histories of Section~\ref{sec:canonical} and put
\[
 q_n(t)=2^{-n}(\lceil 2^nt\rceil-1)^+,\qquad
 U^n_t=\phi_{q_n(t)}(\Xi^{q_n(t)}),\qquad
 X_t=\lim_{n\to\infty}U^n_t ,
\]
with value zero if the limit fails to exist. Each $U^n$ is
left-continuous and adapted, so $X$ is predictable.
Since the dyadic times are countable and $\Xi$ has law $\nu$,
on one event of probability one we have
\[
 U^n_t=\Phi(\Xi)_{q_n(t)}\longrightarrow\Phi(\Xi)_t
 \qquad\text{for every }t\ge0
\]
by continuity of $\Phi(\Xi)$. Hence $\Law(X,\Xi)=P$,
and the residual identities show that $X$ is a strong solution.

Restriction to $E_m$ and projection by $\Pi_m$ preserve the
local bounds and linear growth. We can therefore construct
the Galerkin solutions $X^{[m]}$ on the same noise space.
Fix $T<\infty$ and restrict all paths to $[0,T]$.
We use a variant of the diagonal argument of \citet[Lemma~1.1]{GK},
comparing each approximation directly with the strong solution $X$.
By the tightness estimates in the proof of Proposition~\ref{pr:exist},
along any subsequence we can extract a further subsequence with
\[
 (X^{[m]},X,\Xi)\xrightarrow{\ \mathrm{law}\ }(z_1,z_2,w)
 \quad\text{in }\mathcal X_T^2\times\mathcal W .
\]
For each $j$ the residual $M_j^f$ is continuous on $\mathcal X_T$.
Passing to the limit in
$M_j^f(X^{[m]})=\Xi_j=M_j^f(X)$ for $m\ge j$, we obtain
\[
 M_j^f(z_1)=w_j=M_j^f(z_2)\quad\text{for all }j
 \quad\text{almost surely}.
\]
For $0\le s<t\le T$ and any bounded continuous cylinder test
$F$ of the joint past through $s$, the characteristic function
identity for the increments holds before passage to the limit since
the noise history agrees almost surely with $\Xi^s$ and both
states are adapted. Writing $w^{(k)}=(w_1,\ldots,w_k)$
and passing to the limit, we obtain
\[
 \E\big[F\exp\{i\ip{\theta}{w^{(k)}_t-w^{(k)}_s}\}\big]
 =e^{-|\theta|^2(t-s)/2}\E F,\qquad \theta\in\R^k .
\]
As in Section~\ref{sec:canonical}, $w$ is therefore Brownian in the joint filtration. Since both
states start at $x$, pathwise uniqueness implies $z_1=z_2$
almost surely. By the Portmanteau theorem, along this subsequence,
\[
 \limsup_{m\to\infty}
 \PP\big(\|X^{[m]}-X\|_{\mathcal X_T}\ge\epsilon\big)
 \le\PP\big(\|z_1-z_2\|_{\mathcal X_T}\ge\epsilon\big)=0
 \qquad(\epsilon>0).
\]
The full sequence therefore converges in probability.
Finally, let $Z$ again denote the stochastic convolution of
Lemma~\ref{le:paths}. The projected convolution is $\Pi_m Z$,
so the growth bound in the proof of Proposition~\ref{pr:exist} yields
\[
 \|X^{[m]}-X\|_{\mathcal X_T}^2
 \le C_T\big(1+|x|^2+\|Z\|_{\mathcal X_T}^2\big)
 \in L^1(\Omega)
\]
by Lemma~\ref{le:paths}. Thus $X^{[m]}\to X$ in
$L^2(\Omega;\mathcal X_T)$.
\end{proof}

\section{Two Galerkin limits and a continuum of strong solutions}\label{sec:example}

In the example below the last retained active mode selects one
of two limits. We distinguish them by the signs of the higher modes,
uniformly over bounded sets of initial states. We then restart the two branches on successively
shorter intervals to construct the family in Theorem~\ref{th:nonunique}(ii).

Let $H=L^2(0,\pi)$, $e_j(\xi)=(2/\pi)^{1/2}\sin(j\xi)$ and
$Le_j=j^2e_j$. Fix $1/2<\gamma<1$ and $\varepsilon>0$. Put
\[
 \beta=2\gamma-1,\qquad B=256,\qquad k_n=B^n,\qquad
 \tau_n=k_n^{-2},\qquad r_n(z)=k_n z_{k_n}/B .
\]
Choose a smooth nonincreasing $\phi:\R\to[-1,1]$ equal to $1$
on $(-\infty,0]$ and to $-1$ on $[1/2,\infty)$. Take $n_0\ge1$
so large that $B^2\sum_{n\ge n_0}k_n^{-2\beta}\le\varepsilon^2$
and define
\begin{equation}\label{eq:drift}
 f_{k_n}(z)=B k_n^{-\beta}\phi(r_{n+1}(z))\quad(n\ge n_0),
 \qquad f_j(z)=0\quad(j\notin\{k_n:n\ge n_0\}).
\end{equation}
Thus $\|f\|_\infty\le\varepsilon$. For $d=|z-z'|>0$,
$k_{n+1}/B=k_n$ and the Lipschitz bound on $\phi$ imply
\begin{align*}
 |f(z)-f(z')|^2
 &\le C\sum_{n\ge n_0} k_n^{-2\beta}\min(1,k_n^2d^2)\le C d^2\sum_{k_n\le d^{-1}} k_n^{2-2\beta}
          +C\sum_{k_n>d^{-1}} k_n^{-2\beta}
 \le C_\beta d^{2\beta}.
\end{align*}
Both sums are geometric and $C_\beta$ is independent of $n_0$.
For $z^{(n)}=e_{k_{n+1}}/(2k_n)$, $n\ge n_0$, we have
\[
 |f(z^{(n)})-f(0)|=2B k_n^{-\beta}=2^{1+\beta}B |z^{(n)}|^\beta .
\]
Hence the exponent cannot be increased even at the origin.

\subsection{Order of the spectral approximations}

On the product Wiener space of real continuous paths starting at zero, set
\[
 Z_j(t)=W_j(t)-j^2\int_0^t e^{-j^2(t-s)}W_j(s)\dd s,\qquad
 G^x_j(t)=e^{-j^2t}x_j+Z_j(t).
\]
Set $Z^m=\sum_{j\le m} Z_j e_j$ and let $\Omega_0$ be the Borel
event of convergence of $Z^m$ in $C_{\mathrm{loc}}([0,\infty),H)$.
By integration by parts and Lemma~\ref{le:paths}, on each integer
horizon a subsequence converges uniformly almost surely. Earlier
sums are projections of later ones, so the whole sequence converges
and $\PP(\Omega_0)=1$. There put $Z=\lim_m Z^m$ and $G^x=S(\cdot)x+Z$.
The finite sums $\Pi_m G^x$ are defined on every path.

For $N\ge n_0$ write $X^{N,x}=X^{[k_N],x}$, extended by zero
outside $E_{k_N}$. Projection precedes $L^\gamma$ in the drift
since $k_n^{2\gamma}f_{k_n}(0)=Bk_n$ and $f(0)\notin D(L^\gamma)$.
Set $Y_n^{N,x}(t)=r_n(X_t^{N,x})$ for $n_0\le n\le N$ and
$Y_{N+1}^{N,x}=0$. By \eqref{eq:drift} and $2\gamma-\beta=1$,
\begin{equation}\label{eq:triangular}
 X^{N,x}_{k_n}(t)=G^x_{k_n}(t)+
 B k_n\int_0^t e^{-(t-s)/\tau_n}\phi(Y_{n+1}^{N,x}(s))\dd s .
\end{equation}
The other retained coordinates equal $G^x_j$. Starting with
$\phi(0)=1$ at level $N$, the recursion determines a unique
solution on $[0,t]$, continuous in $x$ and in the finitely many
driving paths with the uniform norm.

For fixed initial data and noise, the map from level $n+1$
to level $n$ in \eqref{eq:triangular} reverses the pointwise
order since $\phi$ is nonincreasing. We therefore write
$z\preceq y$ if the inactive coordinates agree and
$(-1)^nz_{k_n}\le(-1)^ny_{k_n}$ for every $n\ge n_0$.
This order is closed in $H\times H$. Even and odd truncation levels select
the maximal and minimal solutions, respectively.

\begin{proposition}\label{pr:monotone}
On $\Omega_0$, for every $x\in H$ and $i=0,1$,
$X^{N,x}\to X^{(i),x}$ in $C_{\mathrm{loc}}([0,\infty),H)$
as $N\to\infty$ along $N\equiv i\pmod 2$. Each branch preserves
the order in $x$ and is a strong solution for each $x$.
For every $\omega\in\Omega_0$, any continuous path $X$ solving
\eqref{eq:mild} with $x$ and $Z(\omega)$ on $[0,T]$ satisfies
$X^{(1),x}\preceq X\preceq X^{(0),x}$ throughout $[0,T]$.
\end{proposition}

\begin{proof}
Fix $\omega\in\Omega_0$ and $x\in H$. For $M>N$,
$X^{N,x}_{k_N}\ge X^{M,x}_{k_N}$ since the forcing at the
last retained level is maximal. Since $\phi$ is nonincreasing and
the kernels are positive, descending induction in \eqref{eq:triangular}
yields
\begin{equation}\label{eq:order}
 (-1)^{N-n}\big(X^{N,x}_{k_n}(t)-X^{M,x}_{k_n}(t)\big)\ge0,
 \qquad n_0\le n\le N,\quad t\ge0 .
\end{equation}
For $N\ge n$, $(-1)^n X^{N,x}_{k_n}(t)$ is nonincreasing along
even $N$ and nondecreasing along odd $N$. Also
\[
 X^{N,x}=\Pi_{k_N}G^x+\mathcal K_\gamma\big(\Pi_{k_N} f(X^{N,x})\big).
\]
The projections converge uniformly on the compact set $G^x([0,T])$.
The second term is relatively compact in $\mathcal X_T$ by
Lemma~\ref{le:paths} and boundedness of $f$. Within each parity
all limit points agree by monotonicity on active coordinates
and eventual equality on the others. Hence for $N\equiv i\pmod 2$,
\[
 \sup_{t\le T}|\Pi_{k_N}f(X_t^{N,x})-f(X_t^{(i),x})|
 \le C_\beta\|X^{N,x}-X^{(i),x}\|_{\mathcal X_T}^{\beta}
       + B\Big(\sum_{n>N}k_n^{-2\beta}\Big)^{1/2}
 \longrightarrow0 .
\]
Passing to the limit proves \eqref{eq:mild}. At each $t$ take the
parity limit when it exists and zero otherwise. The finite recursions are continuous in $(t,x,w)$,
so this version is jointly Borel by the Cauchy criterion and
uses only the noise path $w$ through $t$.

For $z\preceq y$, since $\phi$ is nonincreasing, descending
induction in \eqref{eq:triangular} preserves the alternating
inequalities. Thus $X^{N,z}\preceq X^{N,y}$ and the order passes
to the limit.
For any $X$ as above, $\phi\le1$ starts the comparison
\eqref{eq:order} with $X$ in place of $X^{M,x}$. The inactive
coordinates equal $G^x_j$, so the odd and even limits bound $X$
from below and above.
\end{proof}

\subsection{An error bound uniform over a ball of initial states}

To distinguish the two limits in Proposition~\ref{pr:monotone},
we control deviations from the alternating sign pattern by
the same events for all initial states in a given ball.
Fix $N\ge n_0$, $R\ge1$ and set
\[
 \sigma_n=(-1)^{N-n},\qquad U_n(t)=k_n Z_{k_n}(t)/B,
 \qquad n_0\le n\le N .
\]
Multiplying \eqref{eq:triangular} by $k_n/B$ yields
\begin{equation}\label{eq:normalized}
 Y_n^{N,x}(t)=e^{-t/\tau_n}r_n(x)
      +\tau_n^{-1}\int_0^t e^{-(t-s)/\tau_n}
                  \phi(Y_{n+1}^{N,x}(s))\dd s + U_n(t) .
\end{equation}
At $N$ we have $\sigma_N\phi(0)=1$. For $n<N$, the definition of
$\phi$ and $\sigma_{n+1}=-\sigma_n$ imply
\[
 \sigma_{n+1}Y_{n+1}^{N,x}(s)\ge\tfrac12
 \quad\Longrightarrow\quad
 \sigma_n\phi(Y_{n+1}^{N,x}(s))=1 .
\]

To allow the initial term to decay, set
\[
 t_n=t_n(R)=\tau_n\log\big(256k_n(1+R)\big),\quad
 h_n=8\tau_{n+1}=\tau_n/8192,\qquad \theta=4096 .
\]
As $w=t_n/\tau_n\ge\log(256^2)$, $w-4\ge256^{-2}(w+\log256)$,
so $t_n-4\tau_n\ge t_{n+1}$. Starting with $I_{N+1}=0$,
set for $n=N,\ldots,n_0$ and $t\ge t_n$
\begin{equation}\label{eq:split}
 \begin{aligned}
 H_n(t)=\frac1{h_n}\int_{t-4\tau_n}^{t-h_n} I_{n+1}(s)\dd s ,\quad
 A_n(t)=\{-\theta\sigma_n U_n(t)+H_n(t)>1536\},
 \quad I_n(t)=\ind_{A_n(t)} .
 \end{aligned}
\end{equation}
Set $I_n(t)=0$ for $t<t_n$. Parameter integration makes $I_n$
jointly Borel in time and paths, using only $W_{k_j}$ through $t$
for $n\le j\le N$. Omitting the last $h_n$ leaves room to test level
$n+1$ at $t$. On $\Omega_0$ we claim
\begin{equation}\label{eq:majorant}
 \ind_{\{\sigma_nY_n^{N,x}(t)<1/2\}}\le I_n(t)
 \qquad (|x|\le R,\ t\ge t_n,\ n_0\le n\le N).
\end{equation}
On $[t-4\tau_n,t]$ the signed forcing is at least $1-2I_{n+1}(s)$,
trivially for $n=N$ and by \eqref{eq:majorant} at $n+1$ otherwise,
since $t-4\tau_n\ge t_{n+1}$. The initial term is bounded by
$R/(256B(1+R))\le1/16$. The kernel has mass $1-e^{-4}$ on this
interval and at most $e^{-4}$ before it. Thus
\begin{align*}
 \sigma_nY_n^{N,x}(t)
 &\ge 1-2e^{-4}-\tfrac1{16}
       -\frac{2}{\tau_n}\int_{t-4\tau_n}^t I_{n+1}(s)\dd s+\sigma_n U_n(t)\\
 &\ge 1-2e^{-4}-\tfrac1{16}
       -\frac{2h_n}{\tau_n}(1+H_n(t))+\sigma_n U_n(t).
\end{align*}
As $2\theta h_n/\tau_n=1$ and
$1/2-2e^{-4}-1/16-2h_n/\tau_n>3/8$, a value below $1/2$
implies $-\theta\sigma_n U_n(t)+H_n(t)>3\theta/8=1536$.
This proves \eqref{eq:majorant} by descending induction.

\subsection{Joint probabilities at several levels}

To recover the parity of $N$ from a block of active modes,
we need to bound the probability that many of the events
$A_n(t)$ occur at the same time. Conditioning on the higher
modes can make the probability of $A_n(t)$ large.
Take $n=N-1\ge n_0$,
$t\ge t_n$ and $a=t-4\tau_n\ge t_N$. On $I=[a,t-h_n]$,
\[
 V_s:=e^{(s-a)/\tau_N}U_N(s)-U_N(a)
 =\frac{k_N}{B}\int_a^s e^{(u-a)/\tau_N}\dd W_{k_N}(u).
\]
Since $V$ is continuous and independent of the nondegenerate
Gaussian $U_N(a)$,
\[
 \PP\left(\sup_{s\in I}U_N(s)<-\tfrac38\right)
 \ge\PP\left(U_N(a)<-\sup_{s\in I}|V_s|
                  -\tfrac38 e^{(t-h_n-a)/\tau_N}\right)>0 .
\]
On the event on the left, $I_N=1$ throughout $I$, so
$H_n(t)=32767$. Independence of $U_n(t)$ and $W_{k_N}$ yields
\[
 \PP(A_n(t)\mid\sigma(W_{k_N}(s):s\le t))
 =\PP(-\theta\sigma_n U_n(t)>1536-32767)>\tfrac12
\]
on this event.

Since $H_n(t)$ depends on $I_{n+1}$ throughout a time interval,
the induction must also control errors at several times
at the next level. This leads to the following joint estimate.

\begin{lemma}\label{le:windows}
Let $p=2^{-1024}$. For $N\ge n\ge n_0$ and $R\ge1$, fix
deterministic $T\ge t_n(R)$, $J\subseteq\{n+1,\ldots,N\}$ and
finite $S\subseteq[t_n,T]$ with gaps at least $8\tau_n$. Then
\begin{equation}\label{eq:windows}
 \PP\left(\bigcap_{t\in S}A_n(t)\ \cap\
                    \bigcap_{j\in J} A_j(T)\right)
 \le p^{|S|+|J|}.
\end{equation}
Either set may be empty, and $T\in S$ and $n+1\in J$ may
hold simultaneously.
\end{lemma}

\begin{proof}
Put $d=|S|$ and $V_n(S)=-\sigma_n\sum_{t\in S}U_n(t)$. Since
\[
 \E U_n(t)U_n(s)=
 \frac{e^{-|t-s|/\tau_n}-e^{-(t+s)/\tau_n}}{2B^2},
\]
the spacing in $S$ bounds each absolute covariance row sum by
$(1+2\sum_{j\ge1}e^{-8j})/(2B^2)\le B^{-2}$.
Thus $V_n(S)$ is centered Gaussian with variance at most $d/B^2$,
so $\E e^{\theta V_n(S)}\le e^{\theta^2 d/(2B^2)}=e^{128d}$.

Write $F_J=\bigcap_{j\in J}A_j(T)$ and
$\mathcal H_{>n}=\sigma(W_{k_j}(s):n<j\le N,\ 0\le s\le T)$.
Then $F_J$ and $H_S=\sum_{t\in S}H_n(t)$ are both
$\mathcal H_{>n}$-measurable, while $V_n(S)$ depends only on
$W_{k_n}$ and is independent of $\mathcal H_{>n}$. On $\bigcap_{t\in S}A_n(t)$,
\eqref{eq:split} implies $\theta V_n(S)+H_S\ge1536d$. Hence
\begin{equation}\label{eq:conditional}
 \begin{aligned}
 \PP\left(F_J\cap\bigcap_{t\in S} A_n(t)\right)
 &\le e^{-1536d}\E\left[\ind_{F_J}e^{H_S}
         \E\big[e^{\theta V_n(S)}\mid\mathcal H_{>n}\big]\right]\\
 &\le e^{-1408d}\E\left[\ind_{F_J}e^{H_S}\right].
 \end{aligned}
\end{equation}
For $n=N$ we have $J=\varnothing$, $H_N=0$ and $e^{-1408}\le p$.

Suppose \eqref{eq:windows} holds at $n+1$ for all admissible
sets with $N,R$ fixed. Put $h=h_n$ and $M=4\tau_n/h-1=32767$. For $0\le u<1$ let
\[
 G_u=\{t-4\tau_n+(j+u)h:t\in S,\ j=0,\ldots,M-1\}.
\]
The common shift $u$ preserves the spacing $h=8\tau_{n+1}$
within each window, and distinct windows are at least
$4\tau_n$ apart. For every $t\in S$,
\[
 t_{n+1}\le t-4\tau_n+uh\le t-(2-u)h\le T-h .
\]
Thus $|G_u|=Md$ and $G_u\cup\{T\}$ is admissible at level
$n+1$, even when $T\in S$.

Substitution in the $M$ cells of length $h$ in each integral
in \eqref{eq:split} and Jensen's inequality yield
\begin{align*}
 H_S=\int_0^1\sum_{s\in G_u}I_{n+1}(s)\dd u ,\qquad
 e^{H_S}\le \int_0^1 \prod_{s\in G_u}\big(1+(e-1)I_{n+1}(s)\big)\dd u .
\end{align*}
Indexed by $(t,j)$, the factors are jointly Borel in $(u,\omega)$.
For fixed $u$ and $K\subseteq G_u$ put
\[
 J'=J\setminus\{n+1\},\qquad
 S'=\begin{cases} K\cup\{T\},& n+1\in J,\\ K,&n+1\notin J.\end{cases}
\]
As $T\notin G_u$, $|S'|+|J'|=|K|+|J|$. Applying the induction
hypothesis to $S',J'$ yields
\[
 \PP\left(F_J\cap\bigcap_{s\in K}A_{n+1}(s)\right)
 =\PP\left(F_{J'}\cap\bigcap_{s\in S'}A_{n+1}(s)\right)
 \le p^{|K|+|J|}.
\]
This includes $K=\varnothing$, even if $S=\varnothing$.
Expanding the product and using Tonelli's theorem, we obtain
\begin{align*}
 \E[\ind_{F_J}e^{H_S}]
 &\le \int_0^1\sum_{K\subseteq G_u}(e-1)^{|K|}
       \PP\left(F_J\cap\bigcap_{s\in K}A_{n+1}(s)\right)\dd u\\
 &\le p^{|J|}(1+(e-1)p)^{Md}.
\end{align*}
Since $M\log(1+(e-1)p)\le M(e-1)p<1$, the right side of
\eqref{eq:conditional} is at most $p^{|J|}e^{-1407d}\le p^{|J|+d}$.
\end{proof}

\subsection{Separation and the number of strong solutions}\label{sec:separation}

\begin{proof}[Proof of Theorem~\ref{th:nonunique}]
For \textup{(i)}, we identify the branch by a Borel function
of the state at any positive time. More precisely, we choose
versions of the processes and a Borel map $D:H\to\{0,1\}$
such that, on a single event of probability one, for all
$x\in H$ and $i=0,1$,
\begin{equation}\label{eq:separate}
 \begin{aligned}
 &X^{[m],x}\longrightarrow X^{(i),x}
     \quad\text{in } C_{\mathrm{loc}}([0,\infty),H)
     \quad(m\to\infty,\ 
       \lfloor\log_{256}m\rfloor\equiv i\pmod 2),\\
 &D(X_t^{(i),x})=i\qquad(t>0).
 \end{aligned}
\end{equation}
For \textup{(ii)}, we allow the label to vary along a prescribed
sequence of times. There is a Borel map $F:H\to[0,1]$ such that
for each strictly increasing sequence $(s_i)_{i\in\mathbb Z}$
with limits $0$ and $\infty$ we can choose strong solutions
$Y^{\mathbf a,x}$ driven by $W$ and a single event of
probability one on which
\begin{equation}\label{eq:labels}
 F(Y^{\mathbf a,x}_{s_i})=a_i
 \qquad (i\in\mathbb Z,\ x\in H,\ \mathbf a\in[0,1]^{\mathbb Z}).
\end{equation}
For constant sequences $a_i=a$ write $Y^{a,x}=Y^{\mathbf a,x}$.
For each $x$ the laws of $Y^{a,x}_{s_i}$ are pairwise singular
at every $s_i$.

For $m<k_{n_0}$ take $X^{[m],x}=\Pi_mG^x$. For $N\ge n_0$ and
$k_N\le m<k_{N+1}$ the additional modes are inactive, so the
unique projected solution is
$X^{[m],x}=X^{N,x}+(\Pi_m-\Pi_{k_N})G^x$. On $\Omega_0$ the
last term tends to zero locally uniformly for every $x$ by
compactness of $G^x([0,T])$. Since $N=\lfloor\log_{256}m\rfloor$,
Proposition~\ref{pr:monotone} proves the convergence in
\eqref{eq:separate}.

The first three steps separate the two limits simultaneously
for all initial states and all positive times. In the last
three we concatenate the two branches, recover the prescribed
labels and prove separation between successive observation times.

\par\smallskip\noindent\textup{\textbf{Step~1.}}\enspace
We first estimate the probability of misidentifying the branch
at a fixed time, uniformly over a ball of initial states.
Fix an integer $R\ge1$. For $\ell\ge n_0$ put
$
 \psi(v)=\max(-1,\min(1,2v))$ and $
 D_\ell(z)=\frac1\ell\sum_{n=\ell}^{2\ell-1}(-1)^n\psi(r_n(z)).
$
Fix $t\ge t_\ell$ and $N\ge2\ell-1$. For $\ell\le n<2\ell$
we have $t_n\le t_\ell$. By \eqref{eq:majorant}, off $A_n(t)$
the $n$th summand at $X_t^{N,x}$ equals $(-1)^n\sigma_n=(-1)^N$
for all $|x|\le R$. Since $|\psi|\le1$, on $\Omega_0$ we have
\[
 |D_\ell(X_t^{N,x})-(-1)^N|\le
       \frac{2}{\ell}\sum_{n=\ell}^{2\ell-1}I_n(t)
       \qquad (|x|\le R).
\]
Let $B_{\ell,N}^R(t)$ be the event that the sum of indicators
exceeds $\ell/4$, and put $q=\lfloor\ell/4\rfloor+1$. For any
$q$ levels take the least as $n$ and the others as $J$ in
Lemma~\ref{le:windows}, with $T=t$ and $S=\{t\}$. A union bound
yields
\[
\PP(B_{\ell,N}^R(t))\le \binom{\ell}{q}p^q
 \le 2^\ell p^{\ell/4}=2^{-255\ell}.
\]

The bound passes to all truncations of a given parity at once.
Writing $I_n=I_n^{R,N}$, we have
$I_{N+1}^{R,N}=0\le I_{N+1}^{R,N+2}$. At $n\le N$ the sign
$\sigma_n$ is unchanged, so \eqref{eq:split} implies
$I_n^{R,N}(s)\le I_n^{R,N+2}(s)$ successively for all $s\ge0$.
Thus $B_{\ell,N}^R(t)$ increases along each parity. By continuity
from below, for $i=0,1$,
\begin{equation}\label{eq:vote}
 B_{\ell,R}^{(i)}(t)=
 \bigcup_{\substack{N\ge2\ell-1\\N\equiv i\pmod 2}} B_{\ell,N}^R(t),
 \qquad
 \PP(B_{\ell,R}^{(i)}(t))\le 2^{-255\ell}.
\end{equation}
On $\Omega_0\setminus B_{\ell,R}^{(i)}(t)$ the bound $1/2$
holds for every such $N$ and every $|x|\le R$. For each $x$ on
this same event, Proposition~\ref{pr:monotone} and continuity of
$D_\ell$ imply $|D_\ell(X_t^{(i),x})-(-1)^i|\le1/2$.

\par\smallskip\noindent\textup{\textbf{Step~2.}}\enspace
To pass from a time grid to all positive times, we need a
pathwise modulus of continuity. Since $\Tr L^{-2}<\infty$,
$\E|L^{-1}(W_t-W_s)|^8\le C|t-s|^4$.
By Kolmogorov's theorem applied to $L^{-1}W$, there is a
Borel event $\Omega_1\subseteq\Omega_0$ of full measure on
which, for every integer $b\ge1$,
\[
 C_b(\omega):=\sup_{k\ge1}
 \sup_{\substack{s,t\in[0,b]\cap\mathbb Q\\s<t}}
 \frac{|W_k(t)-W_k(s)|}{k^2|t-s|^{1/3}}<\infty .
\]
By coordinate continuity the bound holds for all
$0\le s<t\le b$. For arbitrary $b>0$ we use $C_{\lceil b\rceil}$.

On $\Omega_1$, $Z_k(t)=W_k(t)-k^2\int_0^t Z_k(v)\dd v$.
For any solution of the coordinate equations from $x$ and $k=k_n$, $n\ge n_0$,
\[
 \frac{X_k(t)-X_k(s)}{k^2}
 =\frac{W_k(t)-W_k(s)}{k^2}
   +\int_s^t\big[-X_k(v)+k^{2\gamma-2} f_k(X_v)\big]\dd v .
\]
For $|x|\le R$ and $0\le v\le b$,
$|X_k(v)|\le R+\sup_{u\le b}|Z(u)|+B/k$ and
$k^{2\gamma-2}|f_k|\le B/k$. Hence for $0\le s<t\le b$,
$|X_k(t)-X_k(s)|\le C(\omega,R,b)k^2|t-s|^{1/3}$.
As $k_{2\ell}^3=2^{48\ell}$ and $\psi$ is $2$-Lipschitz,
\[
 |D_\ell(X_t)-D_\ell(X_s)|
 \le \frac{2}{B\ell}\sum_{n=\ell}^{2\ell-1} k_n |X_{k_n}(t)-X_{k_n}(s)|
 \le C(\omega,R,b)2^{48\ell}|t-s|^{1/3}.
\]

\par\smallskip\noindent\textup{\textbf{Step~3.}}\enspace
We combine the preceding two estimates on a countable family
of grids. For each integer $m\ge2$ take $R=m$ and a deterministic grid
$\mathcal G_{\ell,m}$ on $[1/m,m]$ with both endpoints, mesh
at most $2^{-160\ell}$ and at most $C_m2^{160\ell}$ points.
For $t_\ell(m)\le1/m$, \eqref{eq:vote} yields
\[
 E_{\ell,m}:=\bigcup_{i=0,1}\ \bigcup_{t\in\mathcal G_{\ell,m}}
                  B_{\ell,m}^{(i)}(t),
 \qquad \PP(E_{\ell,m})\le 2C_m2^{-95\ell}.
\]
Set the finitely many other $E_{\ell,m}$ for each $m$ to
$\varnothing$. By Borel--Cantelli, we obtain
\[
 \Omega_*=\Omega_1\cap\bigcap_{m\ge2}
       \left(\limsup_{\ell\to\infty} E_{\ell,m}\right)^c,
 \qquad \PP(\Omega_*)=1 .
\]
Fix $\omega\in\Omega_*$ and $m\ge2$. For all large $\ell$,
Step~1 applies on the whole ball at every grid point. Applying
Step~2 from a nearest grid point yields, for $i=0,1$,
\[
 \sup_{\substack{|x|\le m\\t\in[1/m,m]}}
 |D_\ell(X_t^{(i),x})-(-1)^i|
 \le \tfrac12+C(\omega,m,m)2^{48\ell}2^{-160\ell/3}
 =\tfrac12+C(\omega,m,m)2^{-16\ell/3}.
\]
For each $x\in H$ and $t>0$, choose $m\ge\max(2,|x|,t,1/t)$.
Then $\liminf_\ell (-1)^i D_\ell(X_t^{(i),x})\ge1/2$ on this same
event. Hence $D(z)=\ind_{\{\liminf_\ell D_\ell(z)<0\}}$ is Borel
and satisfies \eqref{eq:separate}. Its disjoint fibres separate
the marginal laws. The two parity classes exhaust the truncations
for $m\ge k_{n_0}$, proving \textup{(i)} on $\Omega_*$.

\par\smallskip\noindent\textup{\textbf{Step~4.}}\enspace
We construct the solutions in \eqref{eq:labels} by switching
between the two branches before each $s_i$.
Enumerate $\mathbb Q\cap(0,1)$ as $(q_j)_{j\ge1}$. Put
$\ell_j=16^j$, $\delta_j=2^{-160\ell_j}$ and set
$
 F(z)=\limsup_{j\to\infty}q_j\ind_{\{D_{\ell_j}(z)<0\}},
$
omitting $\ell_j<n_0$. Then $F$ is Borel. Fix $(s_i)$ as in \eqref{eq:labels}. For
$i\in\mathbb Z$, $j\ge1$, put
\[
 r_{i,0}=s_{i-1},\qquad r_{i,j}=\max(s_{i-1},s_i-\delta_j),\qquad
 b_{i,j}=\ind_{\{q_j<a_i\}} .
\]
To encode $a_i$, assign branch $b_{i,j}$ to $I_{i,j}=(r_{i,j-1},r_{i,j}]$.
The nonempty intervals are disjoint.
For $\theta_r w=w(r+\cdot)-w(r)$ the formula for $Z_k$ implies
\[
 Z^m(\theta_r w)(u)=Z^m(w)(r+u)-S(u)Z^m(w)(r).
\]
For $w\in\Omega_0$ the right side converges uniformly on bounded
sets of $r,u\ge0$. Thus $\theta_r w\in\Omega_0$ for every $r\ge0$
and the identity holds for $Z$.

The cuts accumulate at zero and at each $s_i$. First retain only
nonempty $I_{i,j}$ with $|i|\le M$, $j\le M$. Partition $(0,\infty)$
at their endpoints, using left-open, right-closed pieces and a final
half-line. Starting at $Y^M_0=x$, use $c=b_{i,j}$ on retained pieces
and $c=1$ on every gap. On a piece starting at $r$ put
\[
 \Phi_c^r(u,z)=X_u^{(c),z}(\theta_r w),\qquad
 Y^M_{r+u}=\Phi_c^r(u,Y^M_r).
\]
At $t=r+u$ this is Borel in $(t,x,\mathbf a,w)$ and uses only
$w$ through $t$, by the pointwise versions in Proposition~\ref{pr:monotone}.
On $\Omega_0$, splitting the drift integral at each join
and using the shift identity for $Z$ shows by induction
that $Y^M$ solves \eqref{eq:mild} globally. Splitting again
at an arbitrary $r\ge0$, we obtain, for every $u\ge0$,
\[
 Y^M_{r+u}=S(u)Y^M_r+
 \int_0^u L^\gamma S(u-v)f(Y^M_{r+v})\dd v
 +Z(\theta_r w)(u).
\]

Increasing $M$ refines only gaps. Suppose $Y^M_r\preceq Y^{M+1}_r$
at an old left endpoint. On retained intervals the same branch
preserves the order. On an old gap the refined path solves the
restarted equation across all new joins. By minimality in
Proposition~\ref{pr:monotone} for every starting state on $\theta_r w$,
throughout the gap
\[
 Y^M_{r+u}=\Phi_1^r(u,Y^M_r)
 \preceq\Phi_1^r(u,Y^{M+1}_r)\preceq Y^{M+1}_{r+u}.
\]
Thus $Y^M\preceq Y^{M+1}$ by induction. At fixed $M$ increasing
the labels coordinatewise decreases $Y^M$ in this order, since
$b_{i,j}$ is nondecreasing in $a_i$ and, for $z\preceq y$,
$\Phi_1^r(u,z)\preceq\Phi_1^r(u,y)\preceq\Phi_0^r(u,y)$.

Fix $w\in\Omega_0$, $x$, $\mathbf a$ and $T>0$. Since
\[
 Y^M=G^x+\mathcal K_\gamma f(Y^M),\qquad
 \sup_{t\le T}|(Y^M_t-G^x_t)_{k_n}|\le B/k_n ,
\]
boundedness of $f$ and Lemma~\ref{le:paths} imply relative
compactness in $\mathcal X_T$. All limit points agree since
the inactive coordinates are fixed and $(-1)^nY^M_{k_n}(t)$
is nondecreasing in $M$ for every $n,t$. Thus the full sequence
converges in $\mathcal X_T$, including at all accumulation
times. The limit inherits the order in $\mathbf a$ and solves
\eqref{eq:mild} by continuity of $\mathcal K_\gamma$ and
H\"older continuity of $f$.

On every noise path define $Y^{\mathbf a,x}_t$ by the
pointwise limit at $t$, using zero if the limit fails to exist.
This preserves joint Borel measurability and dependence only
on the past.

\par\smallskip\noindent\textup{\textbf{Step~5.}}\enspace
We next recover $a_i$ from the state at $s_i$.
Fix $i\in\mathbb Z$ and an integer $R\ge1$. Since
$t_\ell(R)=O_R(\ell\,2^{-16\ell})$ and $\ell_j=16\ell_{j-1}$,
for all large $j$ we have $r_{i,j-1}>s_{i-1}$ and
\[
 d_{i,j}:=r_{i,j}-r_{i,j-1}=\delta_{j-1}-\delta_j
 \ge \tfrac12\,2^{-10\ell_j}\ge t_{\ell_j}(R).
\]
For such $j$ with $\ell_j\ge n_0$, \eqref{eq:vote} and invariance of
Wiener measure under deterministic shifts yield
\[
 A_{i,j,R}:=\theta_{r_{i,j-1}}^{-1}
 \Big(\bigcup_{c=0,1} B_{\ell_j,R}^{(c)}(d_{i,j})\Big),
 \qquad \PP(A_{i,j,R})\le 2\cdot2^{-255\ell_j}.
\]
Set the other events to $\varnothing$. By Borel--Cantelli,
\[
 \Gamma=\Omega_*\cap
 \bigcap_{i\in\mathbb Z,\,R\in\mathbb N_{>0}}
 \left(\limsup_{j\to\infty}A_{i,j,R}\right)^c,
 \qquad \PP(\Gamma)=1 .
\]
This Borel event may depend on $(s_i)$ but involves neither
$x$ nor $\mathbf a$. Fix $w\in\Gamma$ and any $x,i$. By Step~4
we can now choose an integer
\[
 R>|x|+\sup_{u\le s_i}|Z(u)|+
 B\Big(\sum_{n\ge n_0}k_n^{-2}\Big)^{1/2}
 \ \ge\ \sup_{M,\mathbf a,\,u\le s_i}|Y^M_u|.
\]
For all sufficiently large $j$, $w\notin A_{i,j,R}$ and
$\theta_{r_{i,j-1}}w\in\Omega_0$. By Step~1,
\[
 \sup_{\substack{c=0,1\\|z|\le R}}
 \big|D_{\ell_j}(\Phi_c^{r_{i,j-1}}(d_{i,j},z))-(-1)^c\big|
 \le\tfrac12 .
\]
For $M\ge\max\{|i|,j\}$ take $c=b_{i,j}$ and
$z=Y^M_{r_{i,j-1}}$. Applying Step~2 to the global solution
$Y^M$ over the remaining interval of length $\delta_j$, we obtain
\begin{align*}
 |D_{\ell_j}(Y^M_{s_i})-(-1)^{b_{i,j}}|
 &\le |D_{\ell_j}(Y^M_{r_{i,j}})-(-1)^{b_{i,j}}|
       +C(w,R,s_i)2^{48\ell_j}\delta_j^{1/3}\\
 &\le \tfrac12+C(w,R,s_i)2^{-16\ell_j/3}.
\end{align*}
For this fixed $w$, both the lower bound on $j$ and the
estimate are independent of $\mathbf a$. For each $j$ in this
range we first let $M\to\infty$ for each $\mathbf a$ separately,
using Step~4 and continuity of $D_{\ell_j}$. Taking the supremum only
after this limit, we obtain for all sufficiently large $j$
\[
 \sup_{\mathbf a\in[0,1]^{\mathbb Z}}
 |D_{\ell_j}(Y^{\mathbf a,x}_{s_i})-(-1)^{b_{i,j}}|\le\tfrac12+C(w,R,s_i)2^{-16\ell_j/3}<1 .
\]
Hence $\ind_{\{D_{\ell_j}(Y^{\mathbf a,x}_{s_i})<0\}}=b_{i,j}$.
Since every tail of $(q_j)$ is dense in $(0,1)$,
\[
 F(Y^{\mathbf a,x}_{s_i})
 =\limsup_{j\to\infty}q_j\ind_{\{q_j<a_i\}}=a_i .
\]
For the two constant sequences $c=0,1$ redefine
$Y^{c,x}=X^{(c),x}$. This change on two Borel singletons
preserves joint measurability. By Step~3 the eventual signs are unchanged, so \eqref{eq:labels} still holds. Extremality preserves
the order.

\par\smallskip\noindent\textup{\textbf{Step~6.}}\enspace
For constant labels, the order of the solutions propagates
separation from any observation time to all later times.
On $\Gamma$ take any $x$, $0\le a<b\le1$ and $t>0$.
Write $Y^a=Y^{a,x}$, $Y^b=Y^{b,x}$. Then $Y^b\preceq Y^a$.
Choose $s_i<t$. By \eqref{eq:labels} the two states at $s_i$
differ. Since the inactive coordinates agree, for some $n$ we have
$\Delta_n(s_i)>0$, where $\Delta_n=(-1)^n(Y^a_{k_n}-Y^b_{k_n})$.
The noise cancels. By the order at level $n+1$ and monotonicity of $\phi$,
\[
 \Delta_n'+k_n^2\Delta_n
 =Bk_n(-1)^n\big[\phi(r_{n+1}(Y^a))-\phi(r_{n+1}(Y^b))\big]\ge0 .
\]
Hence $\Delta_n(t)\ge e^{-k_n^2(t-s_i)}\Delta_n(s_i)>0$.
This proves injectivity. For the bounded continuous function
\[
 \Psi(z)=\sum_{n\ge n_0}2^{-n}\arctan((-1)^nz_{k_n}),
\]
we have $\Psi(Y^b_t)<\Psi(Y^a_t)$ on $\Gamma$, so
$\E\Psi(Y^b_t)<\E\Psi(Y^a_t)$. Thus the marginal laws differ.
By \eqref{eq:labels}, the fibres of $F$ separate the laws
at each $s_i$, and those of $z\mapsto F(z(s_i))$ separate
the path laws on $[0,T]$ whenever $s_i<T$.

On a prescribed noise space let $\Xi$ and $\Xi^t$ be the full
coordinate path and the history through $t$ from Section~\ref{sec:canonical}.
Let $U(t,p,w)$ denote $X^{[m],x}_t$, $X^{(i),x}_t$ or
$Y^{\mathbf a,x}_t$, with parameters $p$. Each map uses only $w$
through $t$, even when a pointwise limit fails and we assign zero.
Thus $\widehat U_t^p=U(t,p,\Xi^t)$ is predictable for each $p$
by Section~\ref{sec:canonical}. On the event $E$ of that section,
simultaneously for all $t,p$,
\[
 \widehat U_t^p=U(t,p,\Xi(\cdot\wedge t))=U(t,p,\Xi).
\]
The stochastic convolution agrees with that driven by $W$.
Thus \eqref{eq:labels} holds on $E\cap\Xi^{-1}(\Gamma)$.
For the theorem take $s_i=2^i$. Since $\Xi$ has product
Wiener law and $\Gamma\subseteq\Omega_*$,
\[
 \Omega'=E\cap\Xi^{-1}(\Gamma)
 \subseteq E\cap\Xi^{-1}(\Omega_*),\qquad \PP(\Omega')=1 .
\]
Thus all the pathwise assertions hold on the same event $\Omega'$.

Finally $\Xi$ generates the noise $\sigma$-field modulo null sets
since each $W_t(h)$ is an $L^2$ limit of finite coordinate sums.
By the Doob--Dynkin lemma, the rational-time values of any strong
solution are almost surely a Borel function of $\Xi$.
Between Polish spaces there are at most $2^{\aleph_0}$ such maps,
as each is determined by the inverse images of a countable base.
Continuity determines the solution up to indistinguishability.
The constant labels attain the bound.
\end{proof}

Separation at every positive time concerns the selected family.
Indeed, on the product Wiener space, follow $X^{(0),x}$
up to a deterministic $r>0$, then
restart from its value at $r$ with branches $0$ and $1$,
respectively. The two strong solutions agree through $r$,
whereas on $\Omega_0\cap\theta_r^{-1}\Omega_*$ their $D$-values
differ at every later time.

\begin{proof}[Proof of Corollary~\ref{co:sharp}]
For $\gamma\le1/2$ apply Theorem~\ref{th:main}(ii) with
\eqref{eq:dinicond}. For $\gamma>1/2$ put
$\beta=2\gamma-1$. If $\alpha>\beta$, then
$[f]_{\beta,B(x,r)}\le(2r)^{\alpha-\beta}[f]_{\alpha,H}$, so
\eqref{eq:smallcond} holds on sufficiently small balls.
For $\alpha=\beta$ the two limits in Theorem~\ref{th:nonunique}(i) violate both
uniqueness assertions. The same example works for $\alpha<\beta$ since
\[
 [f]_{\alpha,H}\le (2\|f\|_\infty)^{1-\alpha/\beta}
                         [f]_{\beta,H}^{\alpha/\beta}.
\]
In fact the full $\alpha$-H\"older norm can then be arbitrarily small,
as $[f]_{\beta,H}$ in Section~\ref{sec:example} is bounded independently
of $\varepsilon$.
\end{proof}

Corollary~\ref{co:sharp} settles the exponent. For $\beta=2\gamma-1>0$,
$\omega_{f,U}(r)=o(r^\beta)$ suffices after shrinking $U$.
Thus a local bound $C_Ur^\beta/\log^\kappa(e/r)$ for small $r$
suffices for any $\kappa>0$. At the half power the modulus
$C_U/\log^\kappa(e/r)$ is Dini precisely for $\kappa>1$.

%\section*{Acknowledgments}

\bibliographystyle{abbrvnat}
\bibliography{references}
\end{document}